\documentclass[reqno,11pt]{article}

\usepackage{amsfonts,mathrsfs,amsmath,amssymb,mathtools,bm}
\allowdisplaybreaks
\usepackage{booktabs}
\usepackage{cite}
\usepackage{epsfig,epstopdf}
\usepackage{xcolor}
\usepackage{enumitem,xspace,microtype}
\usepackage[mathlines]{lineno}
\usepackage{latexsym,amsthm,graphics,amscd,verbatim}
\usepackage{aliascnt}
\usepackage{algorithm,algorithmicx,algpseudocode}
\usepackage[margin=1in]{geometry}
\usepackage{array,tabularx,caption,boldline,cellspace}
\usepackage{flafter,placeins}
\usepackage[labelformat=simple]{subcaption}
\usepackage[hidelinks]{hyperref}
\usepackage[capitalise]{cleveref}

\crefname{equation}{}{}
\crefname{enumi}{}{}
\Crefname{enumi}{}{}
\crefformat{enumi}{#2#1#3}
\Crefformat{enumi}{#2#1#3}

\algrenewcommand\algorithmicrequire{\textbf{Input:}}
\algrenewcommand\algorithmicensure{\textbf{Output:}}
\algrenewcommand\algorithmiccomment[1]{\hfill$\triangleright$~#1}
\algnewcommand\algorithmicbreak{\textbf{break}}
\algnewcommand\algorithmiccontinue{\textbf{continue}}
\algnewcommand\Break{\State \algorithmicbreak}
\algnewcommand\Continue{\State \algorithmiccontinue}

\makeatletter
\def\@biblabel#1{#1.}
\renewcommand{\@seccntformat}[1]{\csname the#1\endcsname.\hspace{0.5em}}
\makeatother

\newcommand{\email}[1]{\href{mailto:#1}{\nolinkurl{#1}}}

\theoremstyle{definition}
\newtheorem{theorem}{Theorem}[section]
\newaliascnt{assumption}{theorem}
\newtheorem{assumption}[assumption]{Assumption}
\aliascntresetthe{assumption}
\newaliascnt{lemma}{theorem}
\newtheorem{lemma}[lemma]{Lemma}
\aliascntresetthe{lemma}
\newaliascnt{proposition}{theorem}
\newtheorem{proposition}[proposition]{Proposition}
\aliascntresetthe{proposition}
\newaliascnt{corollary}{theorem}
\newtheorem{corollary}[corollary]{Corollary}
\aliascntresetthe{corollary}
\newaliascnt{definition}{theorem}

\aliascntresetthe{definition}
\newaliascnt{example}{theorem}
\newtheorem{example}[example]{Example}
\aliascntresetthe{example}
\newaliascnt{remark}{theorem}

\aliascntresetthe{remark}
\newtheorem*{unnumbereddefinition}{Definition}

\crefname{theorem}{Theorem}{Theorems}
\Crefname{theorem}{Theorem}{Theorems}
\crefname{assumption}{Assumption}{Assumptions}
\Crefname{assumption}{Assumption}{Assumptions}
\crefname{lemma}{Lemma}{Lemmas}
\Crefname{lemma}{Lemma}{Lemmas}
\crefname{proposition}{Proposition}{Propositions}
\Crefname{proposition}{Proposition}{Propositions}
\crefname{corollary}{Corollary}{Corollaries}
\Crefname{corollary}{Corollary}{Corollaries}
\crefname{definition}{Definition}{Definitions}
\Crefname{definition}{Definition}{Definitions}
\crefname{example}{Example}{Examples}
\Crefname{example}{Example}{Examples}
\crefname{remark}{Remark}{Remarks}
\Crefname{remark}{Remark}{Remarks}

\DeclareMathOperator*{\argmin}{arg\,min}
\DeclareMathOperator{\dist}{dist}
\DeclareMathOperator{\gph}{gph}

\DeclareMathOperator{\co}{co}
\DeclareMathOperator{\crit}{crit}
\DeclareMathOperator{\acc}{acc}

\newcommand{\R}{\mathbb{R}}
\newcommand{\B}{\mathbb{B}}

\newcommand{\clco}{\overline{\mathrm{co}}}
\newcommand{\pc}{\partial^{\mathrm c}}

\graphicspath{{./figures/}{./}}

\title{Clarke Stationarity for Optimistic and Pessimistic Bilevel Optimization with Nonunique Lower Solutions}
\date{}
\author{Zhichun Yang\thanks{The Hong Kong Polytechnic University
(\email{zhichun.yang@polyu.edu.hk}).}
\and
Rujun Jiang\thanks{Fudan University (\email{rjjiang@fudan.edu.cn}).}
\and
Man-Chung Yue\thanks{The Hong Kong Polytechnic University
(\email{manchung.yue@polyu.edu.hk}).}
}

\hypersetup{pdftitle={Clarke Stationarity for Optimistic and Pessimistic Bilevel Optimization with Nonunique Lower Solutions},pdfauthor={Zhichun Yang, Rujun Jiang, Man-Chung Yue}}

\begin{document}
\maketitle
\begin{abstract}
We study penalty iterations for optimistic and pessimistic bilevel optimization with possibly nonunique lower-level solutions. Using a uniform local residual bound, we construct a conservative field for the hyperobjective and establish convergence of objective values and stationarity of accumulation points relative to this field. We show, however, that even with a smooth strongly convex hyperobjective and exact solves of strongly convex lower problems, the iteration can converge from an open set of initial points to a non-Clarke-stationary point. We therefore analyze a randomized penalty iteration and establish almost-sure convergence of objective values and Clarke stationarity of every accumulation point for locally Lipschitz hyperobjectives under suitable conditions. Our analysis permits fixed nonconvex lower feasible sets and discontinuous solution mappings with nonconvex values without a uniform lower residual bound. Exploiting definability, we derive outer-iteration complexity bounds for approximate Goldstein stationarity and, under semialgebraicity, expected distance to the Clarke stationary set.
\end{abstract}


\section{Introduction}
\label{sec:intro}

Bilevel optimization arises in various applications, including adversarial training, hyperparameter optimization, meta-learning, and reinforcement learning \cite{LuMei2024,KwonEtAl2024}. In this paper, we focus on bilevel optimization with nonunique lower-level solutions, both optimistic and pessimistic formulations~\cite{KisKovacsMeszaros2021,SalasSvensson2023}. Specifically, let \(\mathcal X\subset\R^n\) be an open domain for the upper-level variable, \(Y\subset\R^m\) be the fixed lower feasible set, and \(f,g\in C^1(\mathcal X\times\R^m)\) denote the upper- and lower-level objectives, respectively. Then, both formulations can be written in the following unified form: 
\begin{equation} \label{eq:bilevel-model}
\min_{x\in\mathcal X}\Phi_\tau(x),\; \Phi_\tau(x):=\tau\min_{z\in S(x)}\tau f(x,z),\; S(x):=\argmin_{y\in Y}g(x,y),\; \tau\in\{-1,+1\}.  
\end{equation}
The choice \(\tau=+1\) gives the optimistic formulation, while \(\tau=-1\) gives the pessimistic formulation. We refer to \(\Phi_\tau\) as the hyperobjective.

When the lower-level problem is unconstrained and strongly convex, implicit differentiation under standard smoothness assumptions yields a smooth hyperobjective \cite[Lemmas~2.1 and~2.2(c)]{GhadimiWang2018}. This provides the basis for the convergence-rate analyses of many gradient and penalty methods \cite{JiYangLiang2021,KwonEtAl2024}. However, in the presence of lower-level constraints or multiple global lower minimizers, the hyperobjective may no longer be smooth, rendering the usual smooth descent estimates inapplicable.

To extend bilevel optimization methods beyond this classical setting, many existing works exploit additional structure of the lower-level solution mapping, such as uniqueness of the lower-level solution \cite{HuXiaoLiuToh2023,XuZhu2023}, local Lipschitz continuity of the solution mapping \cite{JiangBolognani2026}, or the existence of a unique nondegenerate optimistic selection on a solution manifold \cite{MasihaEtAl2026}. Other approaches are based on a finite number of lower-level iterations \cite{LiuEtAl2020BDA}. In particular, Xu and Zhu \cite{XuZhu2023} establish asymptotic Clarke stationarity via neighborhood-gradient approximations. While Kwon et al.\ \cite{KwonEtAl2024} allow constrained nonconvex lower problems with nonunique global solutions, their differentiability analysis of the optimistic hyperobjective relies on Hausdorff--Lipschitz stability, the linear independence constraint qualification (LICQ), and strict complementarity along a solution path. The latter condition may fail even when the lower-level objective is uniformly strongly convex and LICQ holds \cite[Example~2]{KwonEtAl2024}. For linearly constrained strongly convex lower problems, Kornowski et al.\ \cite{KornowskiEtAl2024} and Phan and Wang \cite{PhanWang2025} instead establish finite-time Goldstein stationarity guarantees.

Another approach to handling the lack of smoothness is to work with suitable reformulations or approximations. For example, Lu and Mei \cite{LuMei2024} use structured minimax penalty subproblems to establish approximate Karush--Kuhn--Tucker (KKT) guarantees, while Alcantara and Takeda \cite{AlcantaraTakeda2024} study gradient consistency of regularized value-function approximations under regularity conditions. Of particular relevance to our work are smoothing methods that seek stationarity of the hyperobjective itself. Chen et al.\ \cite[Section~5]{ChenXuZhang2023v1} study Goldstein stationarity using inexact value evaluations, and Staudigl et al.\ \cite{StaudiglEtAl2026} obtain relaxed Goldstein guarantees using Gaussian smoothing and inexact evaluations of a Lipschitz hyperobjective. For both optimistic and pessimistic bilevel optimization, Chen et al.\ \cite{ChenLiSo2025} establish set smoothness of the lower-level solution mapping and weak convexity or concavity of the hyperobjective under the assumptions of an unconstrained lower problem with convex global solution sets, a uniform gradient error bound, and second-order regularity. These structural properties enable them to derive non-asymptotic guarantees for approximate Clarke hyper-stationarity via inexact value evaluations. As lower-level constraints can invalidate these properties, it is natural to ask whether stationarity guarantees can be established without relying on such structure.

In this paper, we pursue this question using penalty directions of the following form:
\begin{equation}
 d_{\tau,\sigma}(x;y,z)
 =\nabla_x f(x,y)+\frac{\tau}{\sigma}
   \bigl[\nabla_xg(x,y)-\nabla_xg(x,z)\bigr].
 \label{eq:direction}
\end{equation}
Here \(\sigma>0\), \(z\in S(x)\), and \(y\) is a global minimizer of \(g(x,\cdot)+\tau\sigma f(x,\cdot)\) over \(Y\). For \(\tau=+1\), this direction is used in first-order penalty methods \cite{ShenChen2023,KwonEtAl2024,ShiEtAl2026}.

The difficulty in extending the analysis of these methods beyond the classical smooth setting is not merely that the hyperobjective may be nonsmooth. Indeed, uniform value approximation alone does not guarantee Clarke gradient consistency (see \cite[Example~4.8]{Schechtman2026}). For bilevel penalties, Kwon et al.\ \cite[Remark~3.8]{KwonEtAl2024} point to localized upper-level smoothing as a possible way to address the difficulties arising from changes in the active lower-level constraints. Along similar lines, Kornowski et al.\ \cite[Algorithm~7 and Theorem~C.4]{KornowskiEtAl2024} analyze perturbed inexact gradient descent under a pointwise gradient error bound. Such an error bound, however, need not hold for the penalty directions in \eqref{eq:direction}. As we show in this paper, these directions may fail to approximate the gradient even at smooth points of the hyperobjective. Furthermore, without a uniform lower-level residual bound, the directions may become unbounded as the penalty parameter vanishes. These difficulties lead us to the following two questions.
\begin{enumerate}[label=(Q\arabic*),ref=Q\arabic*,leftmargin=*,nosep]
\item\label{q:descent}
Can we establish a descent identity for \(\Phi_\tau\) along the
limiting dynamics of the penalty iteration?
\item\label{q:clarke}
Can we modify the penalty iteration so that every accumulation point
of its iterates is Clarke stationary for \(\Phi_\tau\)?
\end{enumerate}

Our answers to these questions lead to the following contributions.

\begin{enumerate}[leftmargin=*,label=(\roman*)]
\item \emph{Conservative fields and descent.}
Under the residual and regularity conditions of \cref{prop:residual-envelope}, the penalty directions are uniformly bounded on compact sets. Drawing on the limiting-field theory of Schechtman \cite{Schechtman2026}, we construct a conservative field \(\mathcal D_\tau^0\) for the hyperobjective that contains \(\pc\Phi_\tau\). The chain rule associated with this field yields a descent identity for the limiting dynamics of the penalty iteration. Under suitable iteration conditions and compact containment, we establish convergence of the objective values and \(\mathcal D_\tau^0\)-stationarity of every accumulation point (\cref{thm:deterministic-field,cor:deterministic-convergence}). We also identify conditions under which \(\mathcal D_\tau^0=\pc\Phi_\tau\) holds locally (\cref{thm:finite-morse}).

\item \emph{Failure of Clarke stationarity.}
Despite the above convergence guarantee, we show that the penalty iteration can fail to attain Clarke stationarity. Specifically, even when the hyperobjective is smooth and strongly convex and both lower problems are strongly convex, the iteration with exact lower solves can converge from an open set of initial points to a non-Clarke-stationary point while its penalty directions vanish (\cref{thm:trap,cor:trap-field}).

\item \emph{Randomized correction.}
Motivated by this counterexample, we analyze a randomized penalty iteration in which both lower problems are evaluated at the same randomly perturbed upper-level point. For uniform-ball perturbations and exact lower solves, the mean penalty direction is the gradient of the ball-smoothed penalty value. Rather than requiring pointwise gradient consistency, we control the bias of this mean direction in terms of the uniform value approximation error and the smoothing radius (\cref{thm:bridge,lem:goldstein-graph}). For a locally Lipschitz \(\Phi_\tau\), under compact containment and suitable global lower-solve accuracy and parameter conditions, we establish almost-sure convergence of the objective values and Clarke stationarity of every accumulation point of the iterates (\cref{thm:sa,thm:residual-free}). Our analysis accommodates fixed nonconvex lower feasible sets and discontinuous lower solution mappings with nonconvex values, without requiring set smoothness or a uniform lower-level residual bound. To our knowledge, this is the first such guarantee for a randomized penalty method covering both optimistic and pessimistic bilevel optimization.

\item \emph{Iteration complexity.}
In addition to asymptotic convergence guarantees, we establish iteration complexity bounds for the randomized penalty iteration. By exploiting definability, we bound the averaged second moment of the penalty directions in terms of the value approximation error. This enables us to derive outer-iteration complexity bounds for attaining approximate Goldstein stationarity and, under additional semialgebraic assumptions, for reducing the expected distance to the Clarke stationary set to a prescribed accuracy (\cref{thm:penalty-complexity}).
\end{enumerate}

\section{Assumptions and preliminaries}
\label{sec:marginals}
We first introduce the notation. For a set \(A\), write \(\operatorname{int}A\), \(\overline A\), \(\co A\), and \(\clco A\)
for its interior, closure, convex hull, and closed convex hull,
respectively. For sets \(A,B\), the notation
\(A\Subset B\) means that \(\overline A\) is compact and contained in
\(B\). For a point \(x\) and a set \(A\), let
\(\dist(x,A):=\inf_{a\in A}\|x-a\|\), with
\(\dist(x,\varnothing)=+\infty\).
For nonempty compact sets \(A,B\subseteq\R^d\), their Hausdorff
distance is \(d_{\mathrm H}(A,B):=\max\{\sup_{a\in A}\dist(a,B),
\ \sup_{b\in B}\dist(b,A)\}\).
For a set-valued map \(D:U\rightrightarrows\R^p\) with \(U\subseteq\R^d\),
its graph is \(\gph D:=\{(x,v)\in U\times\R^p:v\in D(x)\}\).
The map \(D\) is closed if \(\gph D\) is closed in \(U\times\R^p\).
We write \(\R_+=[0,\infty)\),
\(\B_d=\{u\in\R^d:\|u\|\leq1\}\), and
\(\mathbb S^{d-1}=\{u\in\R^d:\|u\|=1\}\). For \(r>0\), let
\(B(x,r):=\{u\in\R^d:\|u-x\|<r\}\).
Throughout, \(\mathcal X\), \(Y\), \(f\), and \(g\) are definable
in a fixed o-minimal structure (see
\cite[Chapter~1, Section~3]{VanDenDries1998} for the definition). Many
objective functions used in applications are definable, including squared
and logistic losses \cite[Section~5.2]{DavisEtAl2020}.
The set \(Y\) is nonempty and closed.
Fix one sign \(\tau\).
The global solution set of the perturbed lower problem is
\begin{equation*}
 T_{\tau,\sigma}(x)
 :=\argmin_{y\in Y}\{g(x,y)+\tau\sigma f(x,y)\},
 \qquad \sigma>0.
\end{equation*}
We also introduce the following notation:
\[
\begin{aligned}
 V_0(x)&=\min_{z\in Y}g(x,z),&
 V_{\tau,\sigma}(x)&=\min_{y\in Y}(g+\tau\sigma f)(x,y),\\
 q_\tau(x)&=\min_{z\in S(x)}\tau f(x,z),&
 \Psi_{\tau,\sigma}(x)&=
 \frac{\tau}{\sigma}[V_{\tau,\sigma}(x)-V_0(x)].
\end{aligned}
\]
The hyperobjective defined in \eqref{eq:bilevel-model}
can therefore be written as \(\Phi_\tau(x)=\tau q_\tau(x)\).

The common compact set in the following assumption lets us pass
to the limit in the perturbed lower-level problems as \(x\) varies and
\(\sigma\downarrow0\). If \(x_j\to\bar x\in\mathcal X\) and
\(\sigma_j\downarrow0\), every sequence
\(y_j\in T_{\tau,\sigma_j}(x_j)\) has a convergent subsequence.
Continuity of \(f\) and \(g\) allows passage to the limit in the
lower-level optimality inequalities, which places every accumulation
point in \(S(\bar x)\) (see the proof of \cref{prop:residual-envelope}).
When \(Y\) is compact, as in
\cite[Assumption~4]{KwonEtAl2024}, we may take \(Q_L=Y\). For unbounded
\(Y\), a sufficient condition is that \(g+\tau\sigma f\) be level-bounded
in \(y\) over \(Y\), locally uniformly in \((x,\sigma)\) near each
\((\bar x,0)\) relative to \(\mathcal X\times[0,\infty)\)
(see \cite[proof of Theorem~3.9]{AlcantaraTakeda2024}).

\begin{assumption}
\label{ass:loc}
For every compact set \(L\Subset\mathcal X\), there are
\(\bar\sigma_L>0\) and a compact definable set \(Q_L\subset Y\) such that,
for all \(x\in L\) and \(0<\sigma\leq\bar\sigma_L\),
\[
 \varnothing\ne S(x)\subset Q_L,
 \qquad
 \varnothing\ne T_{\tau,\sigma}(x)\subset Q_L.
\]
\end{assumption}

The first derivatives of \(f\) and \(g\) are bounded on
\(L\times Q_L\) from \cref{ass:loc}, and \(f(x,\cdot)\) is Lipschitz on
\(Q_L\) uniformly for \(x\in L\).
Fix a compact set \(L\Subset\mathcal X\), and let \(Q_L\) be given
by \cref{ass:loc}.
For any \(\rho_L>0\), set \(N_L:=Q_L+\rho_L\B_m\) and choose a
closed ball containing \(N_L\). Since \(f,g\in C^1(\mathcal X\times\R^m)\), and $L\times N_L$ is compact, there exist
constants \(M_g,M_y,M_x,\ell_f>0\) such that, for all \(x\in L\) and
\(y,z\in N_L\),
\begin{equation}
 \begin{aligned}
  \|\nabla_yf(x,y)\|&\leq M_y,
  &\|\nabla_xf(x,y)\|&\leq M_x,\\
  \|\nabla_xg(x,y)\|& \leq M_g,
  &|f(x,y)-f(x,z)|&\leq \ell_f\|y-z\|.
 \end{aligned}
 \label{eq:reg1}
\end{equation}

\begin{assumption}
\label{ass:gradient-regularity}
For every compact set \(L\Subset\mathcal X\), there exists a
compact neighborhood \(\mathcal A_L\) of \(Q_L\) from \cref{ass:loc}
on which \(\nabla_x f(x,\cdot)\) and \(\nabla_x g(x,\cdot)\) are
Lipschitz continuous with moduli \(\ell_{f,1}\) and \(\ell_{g,1}\),
respectively, for all \(x\in L\).
\end{assumption}

Let us note that \cref{ass:gradient-regularity} holds if
\(f,g\in C^2(\mathcal X\times\R^m)\), and is also a standard assumption
in bilevel optimization, as in \cite[Assumption~2]{JiYangLiang2021}.

\begin{proposition}
\label{prop:value-oracle}
Suppose \cref{ass:loc} holds. For every compact set
\(L\Subset\mathcal X\), there exists \(\sigma_0(L)>0\) such that the
following statements hold for all \(0<\sigma<\sigma_0(L)\).
\begin{enumerate}[label=(\alph*),ref=\alph*]
\item\label{prop:value-oracle:values} The functions \(V_0,V_{\tau,\sigma},\Psi_{\tau,\sigma}\) are locally
Lipschitz on a neighborhood of \(L\). With
\(\eta_L(\sigma)=\sup_L|\Psi_{\tau,\sigma}-\Phi_\tau|\), one always has
\begin{equation}
 0\leq\tau\bigl(\Phi_\tau(x)-\Psi_{\tau,\sigma}(x)\bigr)
 \leq\eta_L(\sigma),\qquad x\in L.
 \label{eq:value-envelope}
\end{equation}
Moreover, \(\Phi_\tau\) is continuous if and only if, for every
compact set \(L\Subset\mathcal X\),
\begin{equation}
\eta_L(\sigma)\longrightarrow0\qquad\text{as }\sigma\downarrow0.
 \label{eq:value-equivalence}
\end{equation}
\item\label{prop:value-oracle:oracle} For each sufficiently small \(\sigma>0\), there exists a set
\(N_{\tau,\sigma,L}\subset L\) of Lebesgue measure zero such that every
\(x\in L\setminus N_{\tau,\sigma,L}\), \(y\in T_{\tau,\sigma}(x)\), and
\(z\in S(x)\) satisfy
\begin{equation}
 d_{\tau,\sigma}(x;y,z)=\nabla\Psi_{\tau,\sigma}(x).
 \label{eq:ae-oracle}
\end{equation}
Moreover, every \(x\in L\), \(y\in T_{\tau,\sigma}(x)\), and \(z\in S(x)\)
satisfy
\begin{equation}
 \|d_{\tau,\sigma}(x;y,z)\|
 \leq M_x+2M_g/\sigma.
 \label{eq:generic-sample}
\end{equation}
\item\label{prop:value-oracle:inexact}
Suppose in addition that \cref{ass:gradient-regularity} holds.
For \(x\in L\) and \(\widehat y,\widehat z\in\mathcal A_L\), set
\(
 e_y=\dist(\widehat y,T_{\tau,\sigma}(x)),
 e_z=\dist(\widehat z,S(x)).
\)
Let 
\(y^*\in T_{\tau,\sigma}(x)\) and \(z^*\in S(x)\) satisfy
\(\|\widehat y-y^*\|=e_y\) and \(\|\widehat z-z^*\|=e_z\). Then
\begin{equation}
 \bigl\|d_{\tau,\sigma}(x;\widehat y,\widehat z)
 -d_{\tau,\sigma}(x;y^*,z^*)\bigr\|
 \leq \ell_{f,1} e_y+\frac{ \ell_{g,1}}{\sigma}(e_y+e_z).
 \label{eq:inexact-transfer}
\end{equation}
\end{enumerate}
\end{proposition}

\begin{proof}
Let \(\widetilde L\Subset\mathcal X\) be compact with
\(L\subset\operatorname{int}\widetilde L\).
Take \(\sigma_0(L)=\min\{\bar\sigma_L,\bar\sigma_{\widetilde L}\}\)
from \cref{ass:loc}. By \cref{ass:loc}, both
\(S(x)\) and \(T_{\tau,\sigma}(x)\) are nonempty for every
\(x\in\widetilde L\) and all sufficiently small \(\sigma>0\).
The same assumption provides a compact set \(Q_{\widetilde L}\subset Y\)
containing both solution sets for all such \(x\) and \(\sigma\).
Continuity of the lower objectives implies that these solution sets are
closed. Hence both \(S(x)\) and \(T_{\tau,\sigma}(x)\) are compact sets.

\emph{Part (\ref{prop:value-oracle:values}).}
On \(U:=\operatorname{int}\widetilde L\), define
\[
H(x,s):=\max_{y\in Q_{\widetilde L}} \{-g(x,y)-\tau s f(x,y)\},\qquad s\in\R.
\]
The functions in the maximum are \(C^1\) in \((x,s)\), and
their values and \((x,s)\)-gradients are jointly continuous in
\((x,s,y)\) on \(U\times\R\times Q_{\widetilde L}\).
For \(0<\sigma<\sigma_0(L)\), the maximizing sets at \(s=0,\sigma\)
are \(S(x),T_{\tau,\sigma}(x)\), respectively, since
\(Q_{\widetilde L}\) contains both global solution sets. Thus
\(H(\cdot,0)=-V_0\) and \(H(\cdot,\sigma)=-V_{\tau,\sigma}\) on \(U\).
The compact maximum theorem \cite[Definition~10.29 and
Theorem~10.31]{RockafellarWets1998} gives local Lipschitz continuity
of \(H\), and hence of \(V_0,V_{\tau,\sigma}\), and \(\Psi_{\tau,\sigma}\)
on \(U\).

Fix \(x\in L\) and \(y_\sigma\in T_{\tau,\sigma}(x)\).
The continuous function \(\tau f(x,\cdot)\) attains \(q_\tau(x)\) at
some \(z\) in the nonempty compact set \(S(x)\).
Evaluating the perturbed objective at \(y_\sigma\)
and at the feasible point \(z\) gives
\[
V_0(x)+\tau\sigma f(x,y_\sigma)
 \leq V_{\tau,\sigma}(x)\leq V_0(x)+\sigma q_\tau(x),
\]
where the first inequality uses \(g(x,y_\sigma)\geq V_0(x)\).
Subtracting \(V_0(x)\) and dividing by \(\sigma>0\) gives
\begin{equation}
\tau f(x,y_\sigma)\leq\tau\Psi_{\tau,\sigma}(x)
 \leq q_\tau(x)=\tau\Phi_\tau(x).
 \label{eq:value-sandwich}
\end{equation}
In particular,
\(\tau(\Phi_\tau-\Psi_{\tau,\sigma})=|\Phi_\tau-\Psi_{\tau,\sigma}|\),
which gives \eqref{eq:value-envelope}.

For \(x\in L\), let \(H_x=H(x,\cdot)\).
The maximum formula in the positive \(s\)-direction
\cite[Theorem~10.31]{RockafellarWets1998}
(see also \cite[Proposition~5.4.9(a)]{Bertsekas2009}) gives
\[
(H_x)'_+(0)=\max_{y\in S(x)}[-\tau f(x,y)]=-q_\tau(x).
\]
Hence \(\tau\Psi_{\tau,\sigma}(x)=(H_x(0)-H_x(\sigma))/\sigma
\to q_\tau(x)\) as \(\sigma\downarrow0\).
Since \(H_x\) is convex as a maximum of affine functions,
\((H_x(\sigma)-H_x(0))/\sigma\) is nondecreasing in \(\sigma>0\).
Thus \(\tau\Psi_{\tau,\sigma}(x)\) is nondecreasing as \(\sigma\downarrow0\).
If \(\Phi_\tau\) is continuous, the continuous errors
\(\tau(\Phi_\tau-\Psi_{\tau,\sigma_j})\) decrease pointwise to zero on
the compact set \(L\) for any \(\sigma_j\downarrow0\) in
\((0,\sigma_0(L))\). Dini's theorem \cite[Theorem~7.13]{Rudin1976}
gives \(\eta_L(\sigma_j)\to0\), and monotonicity gives
\(0\leq\eta_L(\sigma)\leq\eta_L(\sigma_j)\) for \(0<\sigma\leq\sigma_j\).
Conversely, uniform convergence on compact neighborhoods in
\eqref{eq:value-equivalence} makes \(\Phi_\tau\) continuous
\cite[Theorem~7.12]{Rudin1976}.

\emph{Part (\ref{prop:value-oracle:oracle}).}
Apply \cite[Theorem~10.31]{RockafellarWets1998} to the
\(x\)-slices of \(H\) at \(s=0,\sigma\). Both slices are
differentiable outside the union of their two null sets. At every
such differentiability point, each active \(x\)-gradient equals
the gradient of the corresponding slice, so
\[
 \begin{aligned}
  \nabla V_0(x)&=\nabla_xg(x,z),\\
  \nabla V_{\tau,\sigma}(x)
  & =\nabla_xg(x,y)+\tau\sigma\nabla_xf(x,y)
 \end{aligned}
\]
for all \(z\in S(x)\) and \(y\in T_{\tau,\sigma}(x)\).
The definition of \(\Psi_{\tau,\sigma}\) gives \eqref{eq:ae-oracle}.
Equations \eqref{eq:direction} and \eqref{eq:reg1} give
\eqref{eq:generic-sample}.

\emph{Part (\ref{prop:value-oracle:inexact}).}
The distances to \(\widehat y\) and \(\widehat z\) attain their minima
on the nonempty compact sets \(T_{\tau,\sigma}(x)\) and \(S(x)\), respectively.
For any such minimizers \(y^*\) and \(z^*\), \cref{ass:loc} gives
\(y^*,z^*\in Q_L\), so \(\widehat y,\widehat z,y^*,z^*\in\mathcal A_L\).
The triangle inequality in \eqref{eq:direction} and the Lipschitz bounds
of \cref{ass:gradient-regularity} on \(\mathcal A_L\) give
\eqref{eq:inexact-transfer}.
\end{proof}

\section{Conservative fields and convergence of \texorpdfstring{the penalty iteration}{the penalty iteration}}
\label{sec:residual-bound-route}

In this section, we construct a conservative field for \(\Phi_\tau\) 
from the penalty directions and establish a descent formula through its 
chain rule. We derive convergence guarantees for the penalty iteration and give conditions for local equality between this field and the Clarke subdifferential. The proofs of all the main results in this section are in
Section~\ref{sec:section3-proofs}.
We impose the following local error bound for the lower problem.

For a closed convex set \(Y\) and \(\gamma>0\), define the
\emph{natural residual}
(cf.~\cite[Section~1]{SolodovTseng1996}) by
\[
 G_\gamma^g(x,y):=\gamma^{-1}
 [y-\Pi_Y(y-\gamma\nabla_yg(x,y))],
\]
where \(\Pi_Y\) denotes the projection onto \(Y\).
When \(Y=\R^m\), \(G_\gamma^g(x,y)=\nabla_yg(x,y)\).

\begin{assumption}
\label{ass:residual-bound}
The set \(Y\) is convex. For every compact set \(L\Subset\mathcal X\),
there exist constants \(\kappa_L,\gamma_L>0\) and a relatively open set
\(\mathcal U_L\subset Y\) containing \(\bigcup_{x\in L}S(x)\) such that
\begin{equation*}
 \dist(y,S(x))\leq\kappa_L\|G_{\gamma_L}^g(x,y)\|,
 \qquad\forall x\in L,\ \forall y\in\mathcal U_L.
\end{equation*}
\end{assumption}

The error bound in \cref{ass:residual-bound} controls the distance to the global solution set \(S(x)\)
by the norm of the natural residual.
It is local in \(y\) and uniform in \(x\) on each compact set
\(L\Subset\mathcal X\).
For convex lower objectives, \cref{ass:residual-bound} holds if
\(g(x,\cdot)\) has quadratic growth on \(Y\) and
\(\nabla_yg(x,\cdot)\) is Lipschitz continuous, with both constants
uniform in \(x\) on compact subsets of \(\mathcal X\)
\cite[Corollary~3.6]{DrusvyatskiyLewis2018}.
When \(Y=\R^m\), a uniform Polyak--\L{}ojasiewicz (PL)
inequality also implies \cref{ass:residual-bound} under the same
gradient Lipschitz condition
\cite[Theorem~2]{KarimiNutiniSchmidt2016}.
Nonconvex lower problems with nonisolated global minimizers
can also satisfy \cref{ass:residual-bound}.
For example, the problem with \(Y=\R_+^2\) and
\(g(x,y)=(\|y\|^2-1)^2\) satisfies the bound near
\(S(x)\).

\begin{proposition}
\label{prop:residual-envelope}
Suppose \cref{ass:loc,ass:gradient-regularity,ass:residual-bound} hold.
Then for every compact convex set \(L\Subset\mathcal X\) and all
\(x,x'\in L\),
\[
d_{\mathrm H}(S(x),S(x'))\leq\kappa_L\ell_{g,1}\|x-x'\|.
\]
The lower-level value function \(V_0\) is continuously
differentiable on \(\mathcal X\) and satisfies
\(\nabla V_0(x)=\nabla_xg(x,z)\) for every
\(x\in\mathcal X\) and \(z\in S(x)\).
Moreover, the following estimates hold uniformly on every compact set
\(L\Subset\mathcal X\) for all sufficiently small \(\sigma>0\):
\begin{align}
 \sup_{y\in T_{\tau,\sigma}(x)}\dist(y,S(x))&\leq\kappa_LM_y\sigma,
 \label{eq:residual-primal}\\
 0\leq\tau(\Phi_\tau(x)-\Psi_{\tau,\sigma}(x))
 &\leq C_L\sigma,                        \label{eq:residual-value}
\end{align}
where  $C_L=\ell_f\kappa_LM_y$.
Moreover, for any $y\in T_{\tau,\sigma}(x)\text{ and }z\in S(x)$,
\begin{equation}
\|\nabla_xg(x,y)-\nabla_xg(x,z)\|\leq \ell_{g,1} \kappa_LM_y\sigma, \quad \|d_{\tau,\sigma}(x;y,z)\| \leq G_L , \label{eq:residual-sample}
\end{equation}
where \(G_L:=M_x+ \ell_{g,1} \kappa_LM_y\).
\end{proposition}

\subsection{Conservative fields and descent}
\label{sec:conservative}

To establish a descent identity for the hyperobjective
\(\Phi_\tau\), we use the directions \eqref{eq:direction} to construct a
limiting conservative field as \(\sigma\to0\).
Before presenting the construction, we recall the definition of a
conservative field \cite[Definition~2 and Lemma~2]{BoltePauwels2021}.

\begin{unnumbereddefinition}
A closed, locally bounded, nonempty-valued map
\(D:\mathcal X\rightrightarrows\R^n\) is a \emph{conservative field} for a
locally Lipschitz function \(F\) if for every \(T>0\) and every
absolutely continuous curve \(x:[0,T]\to\mathcal X\),
\begin{equation*}
 \frac{d}{dt}F(x(t))=\langle v,\dot x(t)\rangle
 \quad\text{for a.e. }t\in[0,T]\text{ and every }v\in D(x(t)).
\end{equation*}
\end{unnumbereddefinition}

For fixed \(\sigma>0\), collect all pairs of global lower solutions in the field
\begin{equation}
 \mathcal D_{\tau,\sigma}(x)
 :=\clco\{d_{\tau,\sigma}(x;y,z):
        y\in T_{\tau,\sigma}(x),\ z\in S(x)\}.
 \label{eq:fixed-pair-field}
\end{equation}
Define the limiting field by
\begin{equation}
\mathcal D_\tau^0(x):=\clco
 \bigl\{v:\exists\,(x_j,\sigma_j,v_j)\to(x,0,v),\
          \sigma_j>0,\ v_j\in\mathcal D_{\tau,\sigma_j}(x_j)\bigr\}.
 \label{eq:limit-pair-field}
\end{equation}

\begin{theorem}
\label{thm:deterministic-field}
Suppose \cref{ass:loc,ass:gradient-regularity,ass:residual-bound} hold.
Then \(\Phi_\tau\) is locally Lipschitz on
\(\mathcal X\). 
Moreover, the following statements hold on a neighborhood of
each compact set \(L\Subset\mathcal X\) for all sufficiently
small \(\sigma>0\):
\begin{enumerate}[label=(\alph*),ref=\alph*]
\item\label{thm:deterministic-field:fixed-parameter} \(\mathcal D_{\tau,\sigma}=\pc\Psi_{\tau,\sigma}\) is a definable conservative field for
\(\Psi_{\tau,\sigma}\);
\item\label{thm:deterministic-field:uniform-bound} the fields \(\mathcal D_{\tau,\sigma}\) are bounded uniformly in
\(\sigma\) on compact subsets of \(\mathcal X\);
\item\label{thm:deterministic-field:limiting-field}
\(\mathcal D_\tau^0\) is a definable convex-valued conservative field
for \(\Phi_\tau\).
\item\label{thm:deterministic-field:clarke-inclusion}
For every \(x\in\mathcal X\),
\begin{equation}
\pc\Phi_\tau(x)\subseteq\mathcal D_\tau^0(x).
 \label{eq:clarke-in-induced}
\end{equation}
\end{enumerate}
\end{theorem}

\paragraph{Descent for the hyperobjective}
Let \(x:[0,T]\to\mathcal X\) be an absolutely continuous trajectory satisfying
\[
 \dot x(t)\in-\mathcal D_\tau^0(x(t))\qquad\text{almost everywhere}.
\]
By the chain-rule characterization of conservative fields
\cite[Lemma~2]{BoltePauwels2021},
\(\frac{d}{dt}\Phi_\tau(x(t))=-\|\dot x(t)\|^2\) almost everywhere.
Integrating both sides from \(0\) to \(T\) yields
\begin{equation}
 \Phi_\tau(x(T))-\Phi_\tau(x(0))
 =-\int_0^T\|\dot x(t)\|^2\,dt.
 \label{eq:conservative-energy}
\end{equation}
The conservativity of \(\mathcal D_\tau^0\) thus yields the descent identity
\eqref{eq:conservative-energy} for \(\Phi_\tau\)
along the corresponding trajectories. For a sequence \(\{x_k\}\), we denote
its set of accumulation points by \(\acc\{x_k\}\). The next corollary gives
the associated discrete convergence result.

\begin{corollary}
\label{cor:deterministic-convergence}
Under the assumptions of \cref{thm:deterministic-field}, consider
\(x_{k+1}=x_k-\alpha_k\bar d_k\), with computed directions
\(\bar d_k\in\R^n\), where \(\alpha_k>0\), \(\alpha_k\to0\), \(\sum_k\alpha_k=\infty\), and
\(\sigma_k>0\) with \(\sigma_k\to0\). Suppose that \(x_k\in K\) for a
fixed compact set \(K\Subset\mathcal X\), and that there exist
\(y_k\in T_{\tau,\sigma_k}(x_k)\) and \(z_k\in S(x_k)\) such that
\[
 \|\bar d_k-d_{\tau,\sigma_k}(x_k;y_k,z_k)\|\to0.
\]
Then there exists \(\ell\in\R\) such that
\postdisplaypenalty=10000
\[
 \Phi_\tau(x_k)\to\ell,\qquad
 \acc\{x_k\} \subseteq\{x\in\mathcal X:0\in\mathcal D_\tau^0(x)\}.
\]
\makeatletter
\@endparpenalty=10000
\makeatother
\end{corollary}

The following theorem establishes the local equality
\(\mathcal D_\tau^0=\pc\Phi_\tau\) when the lower problem is
unconstrained and has finitely many nondegenerate global minimizers.

\begin{theorem}
\label{thm:finite-morse}
Suppose that the assumptions of \cref{thm:deterministic-field}
hold and that \(Y=\R^m\). Fix \(\bar x\in\mathcal X\), assume \(f,g\) are jointly
\(C^2\) near \(\{\bar x\}\times S(\bar x)\), and suppose
\begin{equation}
 \nabla_{yy}^2g(\bar x,z)\succ0
 \qquad\forall z\in S(\bar x).
 \label{eq:finite-morse}
\end{equation}
Then there exists a neighborhood \(U\) of \(\bar x\) such that
\begin{equation}
 \mathcal D_\tau^0(x)=\pc\Phi_\tau(x)
 \qquad\text{for all }x\in U.
 \label{eq:finite-morse-equality}
\end{equation}
\end{theorem}

\subsection{Proofs of Section~\ref{sec:residual-bound-route}}
\label{sec:section3-proofs}

\begin{proof}[Proof of \Cref{prop:residual-envelope}]
Fix a compact convex set \(L\Subset\mathcal X\). For each \(x\in L\),
\(S(x)\) is nonempty and contained in \(Q_L\) by \cref{ass:loc},
and it is closed since \(g(x,\cdot)\) is continuous. Fix \(x,x'\in L\),
\(z\in Q_L\), and a unit vector \(u\in\R^m\). Since \(Q_L\subset
\operatorname{int}\mathcal A_L\), \(z+tu\in\mathcal A_L\) for all
sufficiently small \(t>0\). By \cref{ass:gradient-regularity}, the gradient
of \(g(\cdot,z+tu)-g(\cdot,z)\) has norm at most \(t\ell_{g,1}\)
along the segment \([x,x']\subseteq L\). The mean-value inequality on
this segment, followed by division by \(t\), gives
\[
\left|\frac{g(x,z+tu)-g(x,z)}{t}
 -\frac{g(x',z+tu)-g(x',z)}{t}\right|
 \leq\ell_{g,1}\|x-x'\|.
\]
As \(t\downarrow0\), the two quotients converge to
\(\langle\nabla_yg(x,z),u\rangle\) and \(\langle\nabla_yg(x',z),u\rangle\),
respectively. Taking the supremum over all unit vectors \(u\)
bounds \(\|\nabla_yg(x,z)-\nabla_yg(x',z)\|\) by \(\ell_{g,1}\|x-x'\|\).
The nonexpansiveness of \(\Pi_Y\) then yields
\[
\|G_{\gamma_L}^g(x,z)-G_{\gamma_L}^g(x',z)\|
 \leq\|\nabla_yg(x,z)-\nabla_yg(x',z)\|
 \leq\ell_{g,1}\|x-x'\|.
\]

Following \cite[Lemma~5(a)]{ShenChen2023} (cf.\ \cite[Lemma~3.6]{KwonEtAl2024}), take any
\(z'\in S(x')\subset Q_L\cap\mathcal U_L\). First-order optimality gives
\(G_{\gamma_L}^g(x',z')=0\). The residual bound in \cref{ass:residual-bound}
at \(x\) and the preceding Lipschitz estimate give
\begin{equation}
\dist(z',S(x))
 \leq\kappa_L\|G_{\gamma_L}^g(x,z')-G_{\gamma_L}^g(x',z')\|
 \leq\kappa_L\ell_{g,1}\|x-x'\|.
 \label{eq:persistence}
\end{equation}
Taking the supremum over \(z'\in S(x')\) and interchanging \(x\) and
\(x'\) gives the Hausdorff bound.

Fix \(x\in\mathcal X\) and a closed ball \(L\Subset\mathcal X\)
of positive radius centered at \(x\). Fix \(0<\sigma<\sigma_0(L)\)
as in \cref{prop:value-oracle}. Choose \(x_j\to x\) in
\(\operatorname{int}L\) outside the null set for this \(\sigma\)
in the proof of \cref{prop:value-oracle}(\ref{prop:value-oracle:oracle}).
For each \(z\in S(x)\), take \(z_j\in S(x_j)\) nearest to \(z\).
These points exist since \(S(x_j)\) is nonempty and compact.
The Hausdorff bound gives \(z_j\to z\), and the gradient
formula at \(x_j\) gives \(\nabla V_0(x_j)=\nabla_xg(x_j,z_j)
\to\nabla_xg(x,z)\), since \(\nabla_x g\) is continuous.
The sequence \(\nabla V_0(x_j)\) is independent of \(z\), so the
active gradients \(\nabla_xg(x,z)\) all coincide.
For the compact maximum representation of \(-V_0\) in the
proof of \cref{prop:value-oracle},
\cite[Theorem~10.31]{RockafellarWets1998} gives local Lipschitz
continuity and regularity, and identifies the limiting
subdifferential with the convex hull of
the active gradients \(-\nabla_x g(x,z)\). This hull is a singleton
at every \(x\). Therefore \cite[Corollary~9.19]{RockafellarWets1998}
gives \(V_0\in C^1(\mathcal X)\) and the asserted gradient formula.

Fix a compact set \(L\Subset\mathcal X\). By definition, the
minimizers of \(g(x,y)+\tau\sigma f(x,y)\) over \(y\in Y\) form
\(S(x)\) at \(\sigma=0\) and \(T_{\tau,\sigma}(x)\) for \(\sigma>0\).
On \(L\times[0,\bar\sigma_L]\), \cref{ass:loc} makes these sets
nonempty and puts their graph in the compact product
\(L\times[0,\bar\sigma_L]\times Q_L\). Restricting the minimization
to \(Q_L\) therefore preserves the solution sets. The objective
is jointly continuous on this product, which contains all
sublevel sets of the restricted problem.
By \cite[Corollary~7.42]{RockafellarWets1998}, the solution mapping
has a closed graph. The part of this graph with
\(y\in Q_L\setminus\mathcal U_L\) is a closed subset of
\(L\times[0,\bar\sigma_L]\times Q_L\), since \(\mathcal U_L\) is relatively
open in \(Y\). Its projection onto the \(\sigma\)-axis is compact and
omits \(0\), since \(S(x)\subset\mathcal U_L\) for all \(x\in L\).
Consequently, \(T_{\tau,\sigma}(x)\subset\mathcal U_L\) for all \(x\in L\)
and all sufficiently small \(\sigma>0\).

Take \(0<\sigma\leq\bar\sigma_L\) sufficiently small that this
inclusion and \eqref{eq:value-sandwich} hold for all \(x\in L\).
Fix \(x\in L\) and \(y\in T_{\tau,\sigma}(x)\subset Q_L\subset N_L\).
First-order optimality gives
\(y=\Pi_Y(y-\gamma_L[\nabla_yg(x,y)+\tau\sigma\nabla_yf(x,y)])\).
Using this identity, the nonexpansiveness of \(\Pi_Y\),
\cref{ass:residual-bound}, and \eqref{eq:reg1} gives
\[
\dist(y,S(x))
 \leq\kappa_L\|G_{\gamma_L}^g(x,y)\|
 \leq\kappa_L\sigma\|\nabla_yf(x,y)\|
 \leq\kappa_LM_y\sigma.
\]
Taking the supremum over \(y\) proves \eqref{eq:residual-primal}.
For the same \(y\), take a nearest \(s\in S(x)\) and any \(z\in S(x)\).
Then \(y,s,z\in Q_L\subset N_L\cap\mathcal A_L\).
Since \(q_\tau(x)\leq\tau f(x,s)\), \eqref{eq:value-sandwich}
and \eqref{eq:reg1} give
\[
0\leq\tau(\Phi_\tau(x)-\Psi_{\tau,\sigma}(x))
 \leq\tau(f(x,s)-f(x,y))\leq\ell_f\|y-s\|\leq C_L\sigma.
\]
The gradient formula gives \(\nabla_xg(x,z)=\nabla_xg(x,s)\).
Hence \cref{ass:gradient-regularity} bounds
\(\|\nabla_xg(x,y)-\nabla_xg(x,z)\|\) by
\(\ell_{g,1}\|y-s\|\leq\ell_{g,1}\kappa_LM_y\sigma\).
Substitution into \eqref{eq:direction} and the bound
\(\|\nabla_xf(x,y)\|\leq M_x\) in \eqref{eq:reg1} give
\(\|d_{\tau,\sigma}(x;y,z)\|\leq M_x+\ell_{g,1}\kappa_LM_y=G_L\).
\end{proof}

\begin{proof}[Proof of \Cref{thm:deterministic-field}]
Since \(L\) is compact and \(\mathcal X\) is open, there exists a
compact definable neighborhood \(B\) of \(L\) such that \(L\subset B\subset\mathcal X\).
For \(0<\sigma\leq\bar\sigma_B\), \cref{ass:loc} gives, for \(x\in B\),
\[
-\tau\Psi_{\tau,\sigma}(x)=
 \max_{y\in Q_B}
 \frac{V_0(x)-g(x,y)-\tau\sigma f(x,y)}{\sigma}.
\]
The maximizers are exactly \(T_{\tau,\sigma}(x)\).
By \cref{prop:residual-envelope}, the functions in the maximum are
\(C^1\) in \(x\), with jointly continuous values and \(x\)-gradients
on \(\operatorname{int}B\times Q_B\). By
\cite[Definition~10.29 and Theorems~9.61 and~10.31]{RockafellarWets1998},
\(-\tau\Psi_{\tau,\sigma}\) is locally Lipschitz on \(\operatorname{int}B\),
and its Clarke subdifferential is the closed convex hull of the gradients of
the maximizing functions.
Substituting \(\nabla V_0(x)=\nabla_xg(x,z)\) for \(z\in S(x)\)
into the gradient of a maximizing function with index \(y\) gives
\(-\tau d_{\tau,\sigma}(x;y,z)\) by \eqref{eq:direction}.
The Clarke scalar rule and \eqref{eq:fixed-pair-field} thus give
\(\pc\Psi_{\tau,\sigma}(x)=\mathcal D_{\tau,\sigma}(x)\).
The functions \(-V_0(x)\) and \(-\tau\Psi_{\tau,\sigma}(x)\) are
definable in their arguments by partial maximization over \(Q_B\)
\cite[Chapter~1, Section~2]{VanDenDries1998}. Since \(\Psi_{\tau,\sigma}\)
is definable and locally Lipschitz on the definable open set
\(\operatorname{int}B\), its Clarke subdifferential is a definable conservative
field there \cite[Lemmas~B.8--B.9]{JiTelgarsky2020}. This proves part~(\ref{thm:deterministic-field:fixed-parameter}). Part (\ref{thm:deterministic-field:uniform-bound}) follows from \eqref{eq:residual-sample} and \cref{eq:fixed-pair-field}.

To prove local Lipschitz continuity of \(\Phi_\tau\) and
part~(\ref{thm:deterministic-field:limiting-field}),
fix \(\bar x\in\mathcal X\) and an open ball \(B\)
centered at \(\bar x\) with \(\overline B\Subset\mathcal X\).
Apply part~(\ref{thm:deterministic-field:fixed-parameter}) and
\cref{prop:residual-envelope} to \(\overline B\). Choose \(\bar\sigma_B>0\)
so that for \(0<\sigma\leq\bar\sigma_B\), \(\Psi_{\tau,\sigma}\) is locally
Lipschitz with \(\pc\Psi_{\tau,\sigma}=\mathcal D_{\tau,\sigma}\) on a
neighborhood of \(\overline B\), and the proposition gives
\begin{equation}
\sup_{\overline B}|\Psi_{\tau,\sigma}-\Phi_\tau|
 \leq C_{\overline B}\sigma,
 \qquad
 \sup_{\substack{x\in\overline B,\ 0<s\leq\bar\sigma_B\\
                  v\in\mathcal D_{\tau,s}(x)}}\|v\|
 \leq G_{\overline B}.
 \label{eq:field-limit-uniform}
\end{equation}
For fixed \(0<\sigma\leq\bar\sigma_B\), the functions in the
maximum in part~(\ref{thm:deterministic-field:fixed-parameter}) have
bounded gradients on a slightly larger closed ball times the compact index
set, so the mean-value inequality makes \(\Psi_{\tau,\sigma}\) Lipschitz
on that ball. For \(x,x'\in\overline B\), Lebourg's mean-value theorem
\cite[Theorem~2.3.7]{Clarke1990} represents
\(\Psi_{\tau,\sigma}(x')-\Psi_{\tau,\sigma}(x)\) as
\(\langle v,x'-x\rangle\), where
\(v\in\mathcal D_{\tau,\sigma}(\xi)\) for some
\(\xi\in[x,x']\subseteq\overline B\). Thus \eqref{eq:field-limit-uniform}
gives
\(|\Psi_{\tau,\sigma}(x')-\Psi_{\tau,\sigma}(x)|
\leq G_{\overline B}\|x'-x\|\).
The uniform convergence in \eqref{eq:field-limit-uniform} gives the
same Lipschitz bound for \(\Phi_\tau\) on \(\overline B\).

Set \(F_\sigma=\Psi_{\tau,\sigma}\circ\Pi_{\overline B}\)
(\(0<\sigma\leq\bar\sigma_B\)) and \(F_0=\Phi_\tau\circ\Pi_{\overline B}\).
The nonexpansive projection preserves the common Lipschitz bound
\(G_{\overline B}\), and \eqref{eq:field-limit-uniform}
gives \(\sup_{\R^n}|F_\sigma-F_0|\leq C_{\overline B}\sigma\).
Set \(D_\sigma=\pc F_\sigma\) for \(0<\sigma\leq\bar\sigma_B\) and
\(D_\sigma\equiv\varnothing\) for the other nonzero parameters.
The families \(F_\sigma\) and \(D_\sigma\) are definable by composition
and \cite[Lemma~4.1]{Schechtman2026}, respectively.
For every \(0<\sigma\leq\bar\sigma_B\),
\(D_\sigma\) is nonempty-valued and bounded by \(G_{\overline B}\)
\cite[Proposition~2.1.2(a)]{Clarke1990}, and \((F_\sigma,D_\sigma)\)
admits a definable variational stratification
\cite[Propositions~2.15 and~3.6]{Schechtman2026}.

By \cite[Corollary~4.5]{Schechtman2026}, the outer graphical limit
of \(D_\sigma\) as \(\sigma\downarrow0\) is a conservative field for
\(F_0\). Its fibers are compact, so their convex hulls are closed
\cite[Theorem~17.2]{Rockafellar1970}. The convexified field
\(\widehat{\mathcal D}\) is conservative for \(F_0\) and contains \(\pc F_0\)
\cite[Proposition~2.15]{Schechtman2026}.
On \(B\), we have \(F_0=\Phi_\tau\) and \(F_\sigma=\Psi_{\tau,\sigma}\)
for \(0<\sigma\leq\bar\sigma_B\). Since \(D_\sigma=\mathcal D_{\tau,\sigma}\) there by
part~(\ref{thm:deterministic-field:fixed-parameter}) and each sequence
\((x_j,\sigma_j)\to(x,0)\) with \(x\in B\) and \(\sigma_j>0\) eventually
lies in \(B\times(0,\bar\sigma_B]\), \eqref{eq:limit-pair-field} yields
\(\widehat{\mathcal D}(x)=\mathcal D_\tau^0(x)\) on \(B\).
Since such balls cover \(\mathcal X\), these local identifications give the
graph and value conditions for \(\mathcal D_\tau^0\) and the inclusion
\(\pc\Phi_\tau\subseteq\mathcal D_\tau^0\) on \(\mathcal X\).

As in part~(\ref{thm:deterministic-field:fixed-parameter}),
the graph of \((x,\sigma)\mapsto\mathcal D_{\tau,\sigma}(x)\) on
\(\mathcal X\times(0,\infty)\) is definable by quantification in
\eqref{eq:fixed-pair-field}. The \(\sigma=0\) section of its closure, restricted to
\(\mathcal X\), gives exactly the pairs \((x,v)\) satisfying the
sequence condition in \eqref{eq:limit-pair-field}. The convex hull
of each fiber is definable using combinations of at most \(n+1\)
vectors \cite[Theorem~17.1]{Rockafellar1970}, and fiberwise closure
gives a definable graph for \(\mathcal D_\tau^0\).
The chain rule in the definition holds locally along each absolutely
continuous curve and hence almost everywhere on its compact time interval
by a finite subcover, so \(\mathcal D_\tau^0\) is conservative for
\(\Phi_\tau\) on \(\mathcal X\).
\end{proof}

\begin{proof}[Proof of \Cref{cor:deterministic-convergence}]
Since \(K\) is compact and \(\mathcal X\) is open, choose finitely
many centers \(a_i\) and radii \(0<r_i<R_i\), \(i=1,\ldots,N\), so that
the open balls \(B(a_i,r_i)\) cover \(K\) and the closed balls
\(\overline B(a_i,R_i)\) lie in \(\mathcal X\). For \(x\in\R^n\), set
\[
\begin{gathered}
 s_i(x)=\frac{\|x-a_i\|^2-r_i^2}{R_i^2-r_i^2},
 \qquad h(s)=
 \begin{cases}
  1,&s\leq 0,\\
  1-3s^2+2s^3,&0<s<1,\\
  0,&s\geq 1,
 \end{cases}\\
 \chi(x)=1-\prod_{i=1}^N\bigl(1-h(s_i(x))\bigr).
 \end{gathered}
\]
It is clear that \(\chi\) is a semialgebraic \(C^1\) function. It equals
\(1\) on the union of the inner balls, and its support is contained in
\(\bigcup_{i=1}^N\overline B(a_i,R_i)\Subset\mathcal X\).
Extend \(F=\chi\Phi_\tau\) and \(E=\chi\mathcal D_\tau^0+\Phi_\tau\nabla\chi\)
by \(0\) and \(\{0\}\) outside \(\mathcal X\), respectively. Both are
definable. \(F\) is locally Lipschitz with compact support, hence bounded
below, and \(E\) is locally bounded with nonempty compact convex values.
The graph of \(E\) is closed since the continuous affine formula preserves
the closed graph of the locally bounded field \(\mathcal D_\tau^0\) on
\(\mathcal X\), and the compact support of \(\chi\) in \(\mathcal X\)
makes \(E\) locally \(\{0\}\) outside \(\mathcal X\).
On \(\mathcal X\), write \(F=m\circ(\chi,\Phi_\tau)\) with \(m(u,v)=uv\).
The coordinate and chain rules \cite[Lemmas~3 and~5]{BoltePauwels2021},
applied along curves in \(\mathcal X\) with coordinate fields
\(\{\nabla\chi\}\) and \(\mathcal D_\tau^0\), give the conservative field
\(E\) for \(F\). Since \(F=0\) and \(E=\{0\}\) off the support of \(\chi\),
\(E\) is conservative for \(F\) on \(\R^n\) by locality.

Set \(v_k=d_{\tau,\sigma_k}(x_k;y_k,z_k)\).
The uniform bound for small \(\sigma_k\) bounds \(\{v_k\}\) on a tail,
and \(\|\bar d_k-v_k\|\to0\) then bounds \(\{\bar d_k\}\).
If \((x_{k_j},\bar d_{k_j})\to(x,v)\), then \(v_{k_j}\to v\).
Since \(\sigma_{k_j}\to0\),
\eqref{eq:limit-pair-field} gives \(v\in\mathcal D_\tau^0(x)=E(x)\)
at this \(x\in K\). The pairs lie in a compact product of \(K\) and
a closed direction ball. Every subsequence therefore has a further
subsequence along which the distance to \(\gph E\) tends to zero. Hence
\[
r_k:=\dist((x_k,\bar d_k),\gph E)\longrightarrow0.
\]
Set \(\delta_k=r_k+(k+1)^{-1}\to0\). For each \(k\) there is
a graph point \((u_k,w_k)\in\gph E\) with
\(\|u_k-x_k\|<\delta_k\) and \(\|w_k-\bar d_k\|<\delta_k\).
Since \(E\) has a closed graph and convex values, these estimates
verify Assumption~3.1(5) by \cite[Remark~3.1(4)]{DingToh2025}.

Let \(C=\{x\in\R^n:0\in E(x)\}\). For every solution \(\xi\) of
\(\dot x\in-E(x)\), \(F\circ\xi\) is absolutely continuous on each
compact time interval since \(F\) is locally Lipschitz. Its conservative
chain rule and the fundamental theorem of calculus give, for each \(s>0\),
\[
F(\xi(s))-F(\xi(0))=-\int_0^s\|\dot\xi(t)\|^2\,dt.
\]
Equality implies \(\dot\xi=0\) almost everywhere on \([0,s]\).
Absolute continuity makes \(\xi\) constant on \([0,s]\), so the
inclusion gives \(\xi(0)\in C\).
Thus \(F\) is a strict Lyapunov function relative to \(C\).
Since \(E\) is conservative and \(F,E\) are definable, \(F(C)\) is
finite \cite[Theorem~5]{BoltePauwels2021} and has empty interior.
These properties and the lower bound on \(F\) verify
Assumption~3.2 of \cite{DingToh2025}.

Apply \cite[Theorem~3.2]{DingToh2025} with field \(E\),
potential \(F\), and
\(\varphi(x)=\|x\|^2/2\), whose smooth gradient is the identity.
In their update~(8) use directions \(\bar d_k\), stepsizes \(\alpha_k\),
and zero noise, so the weighted noise sums vanish. The primal and dual
iterates coincide and are bounded, as are the directions. The conditions
\(\alpha_k\to0\) and \(\sum_k\alpha_k=\infty\) complete the check of \cite[Assumption~3.1]{DingToh2025}. The theorem gives convergence of \(F(x_k)\)
and \(\acc\{x_k\}\subseteq C\). The claimed conclusions follow since
the iterates and their accumulation points lie in \(K\), where
\(F=\Phi_\tau\) and \(E=\mathcal D_\tau^0\).
\end{proof}

\begin{proof}[Proof of \Cref{thm:finite-morse}]
By \eqref{eq:clarke-in-induced}, it suffices to prove
\(\mathcal D_\tau^0(x)\subseteq\pc\Phi_\tau(x)\) near \(\bar x\).
Fix a closed ball \(L\Subset\mathcal X\) centered at \(\bar x\).
The set \(S(\bar x)\) is nonempty and compact by \cref{ass:loc}
and closedness of the minimum level set of \(g(\bar x,\cdot)\).
Each minimizer is isolated by the positive definiteness in
\eqref{eq:finite-morse}, so \(S(\bar x)=\{z_1,\ldots,z_N\}\) is finite. At each
\((\bar x,0,z_i)\), the \(C^1\) map \((x,s,y)\mapsto\nabla_y(g+\tau s f)(x,y)\)
vanishes and has invertible \(y\)-Jacobian by \eqref{eq:finite-morse}.
The implicit function theorem \cite[Theorem~9.28]{Rudin1976}
gives \(C^1\) maps \(t_i:U\times(-\sigma_0,\sigma_0)\to B_i\)
on a common neighborhood \(U\subset\operatorname{int}L\) of \(\bar x\),
where \(B_i\) are disjoint open balls centered at \(z_i\), \(t_i(\bar x,0)=z_i\),
and \(t_i(x,s)\) is the unique stationary point in \(B_i\).

The Hausdorff estimate in \cref{prop:residual-envelope} and
\eqref{eq:residual-primal}, combined by the triangle inequality, bound both
\(d_{\mathrm H}(S(x),S(\bar x))\) and
\(\sup_{y\in T_{\tau,\sigma}(x)}\dist(y,S(\bar x))\) by
\(\kappa_L(\ell_{g,1}\|x-\bar x\|+M_y\sigma)\) for all \(x\in L\) and
sufficiently small \(\sigma>0\). Shrink \(U,\sigma_0\) so this bound is
smaller than every radius of the \(B_i\) for \(x\in U\) and \(0<\sigma<\sigma_0\).
Then both solution sets lie in \(\bigcup_i B_i\), and \(S(x)\) meets every
\(B_i\) by the Hausdorff estimate. Since \(Y=\R^m\), all minimizers are
stationary, and uniqueness in each \(B_i\) gives
\[
S(x)=\{t_i(x,0):1\leq i\leq N\},
 \qquad T_{\tau,\sigma}(x)\subseteq\{t_i(x,\sigma):1\leq i\leq N\}.
\]

For \(x\in U\) and \(|s|<\sigma_0\), define
\[
a_i(x,s):=-\tau\int_0^1 f(x,t_i(x,rs))\,dr,
 \qquad F(x,s):=\max_{1\leq i\leq N} a_i(x,s).
\]
Joint continuity of the integrand and its parameter derivatives on compact
parameter rectangles times \([0,1]\) makes differentiation under the
integral valid \cite[Theorem~9.42]{Rudin1976} and the resulting partials
continuous, so each \(a_i\) is jointly \(C^1\). Stationarity gives
\(\frac{d}{ds}(g+\tau s f)(x,t_i(x,s))=\tau f(x,t_i(x,s))\).
Since \(g(x,t_i(x,0))=V_0(x)\), the fundamental theorem of calculus on
\([0,s]\) gives \(a_i(x,s)=[V_0(x)-(g+\tau s f)(x,t_i(x,s))]/s\) for \(s>0\).
The feasible branches include the perturbed global minimizers, which
exist by \cref{ass:loc} for \(\sigma_0\) small enough, so
\(F(x,s)=-\tau\Psi_{\tau,s}(x)\) for \(0<s<\sigma_0\), while
\(a_i(x,0)=-\tau f(x,t_i(x,0))\) gives \(F(x,0)=-\tau\Phi_\tau(x)\).

Fix \(x\in U\) and take a sequence
\((x_j,\sigma_j,v_j)\to(x,0,v)\) as in \eqref{eq:limit-pair-field}.
For all large \(j\), \(x_j\in U\) and \(0<\sigma_j<\sigma_0\), so
\cref{thm:deterministic-field}(\ref{thm:deterministic-field:fixed-parameter})
on \(L\) and the Clarke scalar rule give
\(-\tau v_j\in\pc(F(\cdot,\sigma_j))(x_j)\).
Let \(I(u,s):=\operatorname*{arg\,max}_{1\leq i\leq N}a_i(u,s)\).
The Clarke formula for the finite maximum of \(C^1\) functions
\cite[Theorems~9.61 and~10.31]{RockafellarWets1998} expresses
\(-\tau v_j\) as a convex combination of
\(\nabla_xa_i(x_j,\sigma_j)\) with \(i\in I(x_j,\sigma_j)\).
Every index outside \(I(x,0)\) has a strict value gap at \((x,0)\).
Continuity of the finitely many branches thus gives
\(I(x_j,\sigma_j)\subseteq I(x,0)\) for all large \(j\).
Using the same convex weights for the gradients at \((x,0)\) and the
Clarke maximum formula there gives
\[
\dist(-\tau v_j,\pc(-\tau\Phi_\tau)(x))
 \leq\max_{i\in I(x,0)}
 \|\nabla_xa_i(x_j,\sigma_j)-\nabla_xa_i(x,0)\|\longrightarrow0.
\]
The Clarke subdifferential \(\pc(-\tau\Phi_\tau)(x)
=-\tau\pc\Phi_\tau(x)\) is closed and convex, so
\(\pc\Phi_\tau(x)\) contains every such \(v\) and hence their closed convex
hull \(\mathcal D_\tau^0(x)\).
\end{proof}

\section{Limitations of \texorpdfstring{the penalty iteration}{the penalty iteration}}
\label{sec:trap}

The convergence result in \cref{cor:deterministic-convergence}
guarantees stationarity with respect to \(\mathcal D_\tau^0\) but does not   in general 
guarantee Clarke stationarity for \(\Phi_\tau\). The following theorem demonstrates this limitation even with
a smooth hyperobjective, strongly convex lower-level problems,
and exact lower-level solves.

\begin{theorem}
\label{thm:trap}
There exists an instance of the bilevel problem \eqref{eq:bilevel-model}
with a smooth hyperobjective \(\Phi_\tau\)
such that, for every \(x\in\mathcal X\) and \(\sigma>0\), the functions
\(g(x,\cdot)\) and \(g(x,\cdot)+\tau\sigma f(x,\cdot)\) are strongly
convex on \(Y\).
There are positive sequences $\{\alpha_k \}$, $\{\sigma_k\}$ satisfying
\(\alpha_k\to0\), \(\sum_k\alpha_k=\infty\), and \(\sigma_k\to0\),
and a nonempty open set of initial points such that, for each initial
point in that set,
there are exact lower solutions \(y_k\in T_{\tau,\sigma_k}(x_k)\) and
\(z_k\in S(x_k)\) for which the iteration
\[
 x_{k+1}=x_k-\alpha_k d_{\tau,\sigma_k}(x_k;y_k,z_k)
\]
converges to a point that is not Clarke stationary for \(\Phi_\tau\),
while \(d_{\tau,\sigma_k}(x_k;y_k,z_k)\to0\).
\end{theorem}

\begin{proof}

Fix \(\tau\in\{-1,+1\}\). Consider the instance of the bilevel problem \eqref{eq:bilevel-model}
with \(\mathcal X=\R^2\) and
\(Y=\R_+^2\). Write \(x=(u,w)\) and set \(a=(1,1)\), \(c=(1,-1)\),
and \(b=\tau/2\). The lower-level objective \(g\) and the upper-level
objective \(f\) are defined by
\begin{equation}
 g((u,w),y)=\tfrac12\|y-ua\|^2,
 \qquad
 f((u,w),y)=\tfrac12(u^2+w^2)+bu+\langle c,y\rangle .
 \label{eq:trap-data}
\end{equation}
The functions \(g(x,\cdot)\) and \(g(x,\cdot)+\tau\sigma f(x,\cdot)\)
are strongly convex on \(Y\). Their minimizers are given by
\(
 s(u)=\Pi_Y(ua)=(u_+,u_+),
 t_{\tau,\sigma}(u)=\Pi_Y(ua-\tau\sigma c),
\)
where \(r_+:=\max\{r,0\}\) for \(r\in\R\).
For this instance both minimizers are unique. For \(x=(u,w)\), write
\(d_{\tau,\sigma}(u,w):=d_{\tau,\sigma}(x;t_{\tau,\sigma}(u),s(u))\).
Since \(\langle c,s(u)\rangle=0\), the hyperobjective is given by
\begin{equation}
 \Phi_\tau(u,w)=\tfrac12(u^2+w^2)+\tfrac\tau2u.
 \label{eq:trap-target}
\end{equation}
This function is smooth and has the unique minimizer \(x^*=(-\tau/2,0)\).

Set \(\sigma_k=(k+2)^{-1}\) and \(\alpha_k=\sigma_k/2\).
Let \(x_0=(u_0,w_0)\) satisfy \(0<\tau u_0<1/2\) and \(w_0\in\R\).
In the region \(0<\tau u<\sigma\), direct substitution of the two
projections gives
\[
 d_{\tau,\sigma}(u,w)=(u-\tau/2+u/\sigma,w).
\]
Set \(v_k=\tau u_k\). The updates are
\(v_{k+1}=\frac{k+1}{2(k+2)}v_k+\frac1{4(k+2)}\) and
\(w_{k+1}=\left(1-\frac1{2(k+2)}\right)w_k\).
The recurrences have the explicit solutions
\begin{equation}
v_k=\frac{1/2+(v_0-1/2)2^{-k}}{k+1},\qquad
 w_k=w_0\prod_{j=0}^{k-1}\left(1-\frac{1}{2(j+2)}\right).
 \label{eq:trap-closed}
\end{equation}
Since \(0<v_0<1/2\), the right-hand side for \(v_k\) lies in
\((0,1/[2(k+1)])\) and \(1/[2(k+1)]\leq\sigma_k\), so
\cref{eq:trap-closed} holds for the iterates for all \(k\in\mathbb N\)
by induction. The inequality \(1-t\leq e^{-t}\) and divergence of
\(\sum_{j=0}^{\infty}[2(j+2)]^{-1}\) give \(w_k\to0\).
Thus \(x_k=(u_k,w_k)\to(0,0)\) and
\(d_{\tau,\sigma_k}(x_k)=(\tau[(k+3)v_k-1/2],w_k)\to0\).
Finally,
\(\nabla\Phi_\tau=(u+\tau/2,w)\), and completing the square in
\eqref{eq:trap-target} gives
\[
 \|\nabla\Phi_\tau(x_k)\|\to\tfrac12,
 \qquad \Phi_\tau(x_k)-\min\Phi_\tau\to\tfrac18.
\]
Thus \(\bar x=(0,0)\) is not Clarke stationary for \(\Phi_\tau\).
The preceding conclusions hold for every initial point in the nonempty
open set \(U=\{(u,w):0<\tau u<1/2,\ w\in\R\}\).
\end{proof}

The first component of the exact direction is independent of \(w\). Write
\(d_{\tau,\sigma}^{(1)}(u):=[d_{\tau,\sigma}(u,w)]_1\). Then, for
all \(u\in\R\),
\begin{equation}
 d_{\tau,\sigma}^{(1)}(u)=u+\tau/2-\tau(1-|u|/\sigma)_+.
 \label{eq:trap-triangle}
\end{equation}
The second component is \(w\), so the direction equals
\(\nabla\Phi_\tau(u,w)\) whenever \(|u|\geq\sigma\).
The following corollary gives an explicit expression for the limiting
conservative field in this example.

\begin{corollary}
\label{cor:trap-field}
For the instance constructed in the proof of \cref{thm:trap},
\begin{equation}
 \mathcal D_\tau^0(u,w)=
 \begin{cases}
 \{(u+\tau/2,w)\},&u\ne0,\\
 [-1/2,1/2]\times\{w\},&u=0.
 \end{cases}
 \label{eq:trap-limit-field}
\end{equation}
Consequently,
\[
 0\in\mathcal D_\tau^0(0,0),
 \qquad
 \pc\Phi_\tau(0,0)=\{(\tau/2,0)\}.
\]
\end{corollary}

\begin{proof}
The lower solutions are unique, so
\(\mathcal D_{\tau,\sigma}(u,w)=\{(d_{\tau,\sigma}^{(1)}(u),w)\}\)
by the definition \eqref{eq:fixed-pair-field}.
Consider \((u_j,w_j,\sigma_j)\to(u,w,0)\) with \(\sigma_j>0\).
If \(u\ne0\), then \(|u_j|>\sigma_j\) for all sufficiently large \(j\).
Equation \eqref{eq:trap-triangle} gives
\(d_{\tau,\sigma_j}^{(1)}(u_j)=u_j+\tau/2\to u+\tau/2\).
The constant base sequence \((u_j,w_j)=(u,w)\) realizes this limit.
The set of limits in \eqref{eq:limit-pair-field} is therefore the
closed convex singleton \(\{(u+\tau/2,w)\}\), which equals
\(\mathcal D_\tau^0(u,w)\).

If \(u=0\), the bounds \(0\leq(1-|u_j|/\sigma_j)_+\leq1\) in
\eqref{eq:trap-triangle} and \(w_j\to w\) place every limit in
\([-1/2,1/2]\times\{w\}\).
Conversely, for each \(t\in[-1,1]\), set \(u_j=t\sigma_j\) and \(w_j=w\).
Equation \eqref{eq:trap-triangle} gives
\[
(d_{\tau,\sigma_j}^{(1)}(u_j),w_j)
          \longrightarrow(\tau(|t|-1/2),w).
\]
As \(t\) ranges over \([-1,1]\), these limits fill
\([-1/2,1/2]\times\{w\}\). This set is closed and convex, so
\eqref{eq:limit-pair-field} gives
\(\mathcal D_\tau^0(0,w)=[-1/2,1/2]\times\{w\}\).
Finally, \eqref{eq:trap-target} gives
\(\pc\Phi_\tau(0,0)=\{\nabla\Phi_\tau(0,0)\}=\{(\tau/2,0)\}\),
and \eqref{eq:trap-limit-field} gives \(0\in\mathcal D_\tau^0(0,0)\).
\end{proof}

\section{Randomized correction and Clarke stationarity}
\label{sec:randomized-correction}

\Cref{sec:residual-bound-route} answers (\ref{q:descent}) by establishing a
descent formula for \(\Phi_\tau\). The counterexample in \cref{sec:trap}
shows that the penalty iteration based on
\eqref{eq:direction} does not guarantee Clarke stationarity of its
accumulation points in general. To address (\ref{q:clarke}), we introduce
a randomized correction of these directions based on ball averaging.
The proofs of Theorem~\ref{thm:bridge},
Lemma~\ref{lem:goldstein-graph}, and Theorem~\ref{thm:sa} are in
Section~\ref{sec:section5-proofs}.

\subsection{Ball averaging and Goldstein subdifferentials}
\label{sec:bridge}

The randomized correction evaluates the penalty direction
\eqref{eq:direction} at \(q=x+\delta U\), where \(\delta>0\) and
\(U\sim\operatorname{Unif}(\B_n)\). To relate the mean exact direction to
the Clarke subgradients of \(\Phi_\tau\) on the query ball, we compare
the gradients of the ball averages of the penalty value
\(\Psi_{\tau,\sigma}\) and the hyperobjective \(\Phi_\tau\). For a locally
Lipschitz \(F\) on an open neighborhood of the ball, write
\(F_\delta(x):=\mathbb E[F(x+\delta U)]\).

Fix a compact query region \(Q\Subset\mathcal X\) and suppose
\cref{ass:loc} holds. For each sufficiently small \(\sigma>0\), the sets
\(S(q)\) and \(T_{\tau,\sigma}(q)\) are nonempty for every \(q\in Q\).
Their common domain of nonempty values is the intersection of the
projections of their definable graphs onto \(\mathcal X\). Definable
choice on this domain gives selections \(z_\sigma(q)\in S(q)\) and
\(y_{\tau,\sigma}(q)\in T_{\tau,\sigma}(q)\), which are Borel measurable
by cell decomposition. For \(q\in Q\), write
\(d^{\mathrm{sel}}_{\tau,\sigma}(q):=
d_{\tau,\sigma}(q;y_{\tau,\sigma}(q),z_\sigma(q))\).
For each sufficiently small \(\sigma>0\), let \(M_\sigma\) be any deterministic uniform upper bound on the norms of all exact directions on \(Q\), whose existence is guaranteed by \eqref{eq:generic-sample}. 
The same proposition
gives \(d^{\mathrm{sel}}_{\tau,\sigma}(q)=\nabla\Psi_{\tau,\sigma}(q)\)
outside a Lebesgue null set. For \(x+\delta\B_n\subset\operatorname{int}Q\),
the uniform query has a density, so this identity holds almost surely.
The gradient formula in the proof of \cref{thm:bridge} then gives
\[
 F_{\sigma,\delta}(x):=(\Psi_{\tau,\sigma})_\delta(x),
 \qquad
 h_{\sigma,\delta}(x):=\mathbb E[d^{\mathrm{sel}}_{\tau,\sigma}(x+\delta U)]
 =\nabla F_{\sigma,\delta}(x).
\]

When \(\Phi_\tau\) is locally Lipschitz near \(Q\), the gradient
\(\nabla(\Phi_\tau)_\delta(x)\) is an average of Clarke subgradients
over the same ball. It thus belongs to their closed convex hull
\(\partial_\delta\Phi_\tau(x)\). For a locally Lipschitz \(F\) on an
open neighborhood of \(x+\delta\B_n\), this hull is the Goldstein
subdifferential~\cite{Goldstein1977}
\[
 \partial_\delta F(x):=\clco\!\bigcup_{\|q-x\|\leq\delta}\pc F(q),
 \qquad \delta\geq0,\qquad \partial_0 F(x)=\pc F(x).
\]
For Gaussian smoothing, related results connecting the smoothed gradient and Hessian to the first- and second-order Goldstein subdifferentials can be found in \cite[Theorem~3.6]{LeiPongSunYue2025} and \cite[Theorem~3.2]{LeiEtAl2026}, respectively.
By linearity of the ball average, the difference of the two gradients
is \(\nabla(\Psi_{\tau,\sigma}-\Phi_\tau)_\delta(x)\). Its norm bounds the
distance from \(h_{\sigma,\delta}(x)\) to \(\partial_\delta\Phi_\tau(x)\).
The proof of \cref{thm:bridge} bounds this norm using the uniform
value error from \cref{prop:value-oracle}(\ref{prop:value-oracle:values}),
\begin{equation}
 \eta_Q(\sigma)=\sup_{q\in Q}|\Psi_{\tau,\sigma}(q)-\Phi_\tau(q)|.
 \label{eq:uniform-value-error}
\end{equation}
The geometric factor in the estimates is
\(c_n=2v_{n-1}/v_n=n\mathbb E|W_1|=\Theta(\sqrt n)\), where \(v_j\) is
the volume of the \(j\)-dimensional unit ball, \(v_0=1\), and \(W_1\)
is the first coordinate of \(W\sim\operatorname{Unif}(\mathbb S^{n-1})\).
In particular, \(c_1=1\).

\begin{theorem}
\label{thm:bridge}
Suppose \cref{ass:loc} holds, and let \(Q\Subset\mathcal X\) be compact.
Assume that \(\Phi_\tau\) is locally Lipschitz on an open neighborhood of
\(Q\). 
For every sufficiently small \(\sigma>0\) and every \(\delta>0\),
\(F_{\sigma,\delta}\) is continuously differentiable on
\(\{x\in\mathcal X:x+\delta\B_n\subset\operatorname{int}Q\}\).
For all \(x,x'\) in this set, it holds that 
\begin{equation}\label{eq:bridge-unbiased}
h_{\sigma,\delta}=\nabla F_{\sigma,\delta},\qquad\|h_{\sigma,\delta}(x)\|\leq M_\sigma,
\end{equation}
and 
\begin{equation}\label{eq:bridge-smooth}
\|h_{\sigma,\delta}(x)-h_{\sigma,\delta}(x')\| \leq\frac{c_nM_\sigma}{\delta}\|x-x'\|.
\end{equation}
In particular, 
\begin{equation}\label{eq:bridge-goldstein}
\dist(h_{\sigma,\delta}(x),\partial_\delta\Phi_\tau(x))
 \leq\|h_{\sigma,\delta}(x)-\nabla(\Phi_\tau)_\delta(x)\|
 \leq\frac{c_n\eta_Q(\sigma)}{2\delta}.
\end{equation}
\end{theorem}

\subsection{Randomized algorithm and convergence analysis}
\label{sec:stationarity}
\label{sec:sa-framework}

The ball-averaging construction in \cref{thm:bridge} leads to the randomized
penalty iteration in \cref{alg:randomized-penalty}. We require all queries to
lie in \(\mathcal X\) and both lower solution sets to be nonempty at each query.
The algorithm assumes access to approximate global lower solutions; it does
not specify their computational cost.
With exact lower solves, a two-point estimator of the penalty value
\cite{LinZhengJordan2022} has the same conditional mean as the exact penalty
direction by the ball-to-sphere formula. Its norm is bounded by
\(n(L_\Phi+\eta_Q(\sigma)/(2\delta))\), where \(L_\Phi\) bounds the Lipschitz
modulus of \(\Phi_\tau\) on the query balls; it requires two lower-solve
pairs per iteration rather than one.

\begin{algorithm}[htbp]
\caption{Randomized penalty iteration}
\label{alg:randomized-penalty}
\small
\begin{algorithmic}[1]
\Require Initial point \(x_0\in\mathcal X\), sign \(\tau\in\{-1,+1\}\),
positive schedules $\{\alpha_k\}$, $\{\sigma_k\}$, $\{\delta_k\}$, and accuracy levels
\(\epsilon_k>0\).
\For{\(k=0,1,\ldots\)}
\State Draw \(U_k\sim\operatorname{Unif}(\B_n)\) independently of the past
and set \(q_k=x_k+\delta_kU_k\).
\State Compute \(\widehat y_k\) and \(\widehat z_k\) such that
\(\dist(\widehat y_k,T_{\tau,\sigma_k}(q_k))\leq\epsilon_k\) and
\(\dist(\widehat z_k,S(q_k))\leq\epsilon_k\).
\State Compute
\(\widehat d_k:=d_{\tau,\sigma_k}(q_k;\widehat y_k,\widehat z_k)\)
using \eqref{eq:direction}.
\State Update
\begin{equation}
 x_{k+1}=x_k-\alpha_k\widehat d_k.
 \label{eq:sa-update}
\end{equation}
\EndFor
\end{algorithmic}
\end{algorithm}

Let \(\mathcal F_k\) be the \(\sigma\)-algebra generated by \(x_0\)
and all query and solver randomness before iteration \(k\). We assume
\(U_k\) is independent of \(\mathcal F_k\) and that the computed points
\(\widehat y_k,\widehat z_k\) are \(\mathcal F_{k+1}\)-measurable.
The initial point \(x_0\) is \(\mathcal F_0\)-measurable. For the
deterministic schedules used below, each update uses
\(\mathcal F_{k+1}\)-measurable inputs if \(x_k\) is
\(\mathcal F_k\)-measurable, so \eqref{eq:sa-update} gives this
measurability by induction.

For the analysis, take nearest exact reference points
\(y_k^*\in T_{\tau,\sigma_k}(q_k)\) and \(z_k^*\in S(q_k)\) as in
\cref{prop:value-oracle}(\ref{prop:value-oracle:inexact}).
The nearest-point correspondences have definable graphs by quantification
over the exact solution sets, so definable choice and cell decomposition
give Borel selectors in \((q_k,\widehat y_k)\) and \((q_k,\widehat z_k)\),
respectively. These inputs are \(\mathcal F_{k+1}\)-measurable, so the
selected points and \(d_k:=d_{\tau,\sigma_k}(q_k;y_k^*,z_k^*)\) are
\(\mathcal F_{k+1}\)-measurable.
When \(x_k+\delta_k\B_n\subset\operatorname{int}Q\) almost surely and
\(\sigma_k\) is sufficiently small for \(Q\), the conditional ball density
of \(q_k\) and \cref{prop:value-oracle}(\ref{prop:value-oracle:oracle}) give
\(d_k=d^{\mathrm{sel}}_{\tau,\sigma_k}(q_k)\) almost surely.

The following lemma will be used in the convergence analysis of
\cref{alg:randomized-penalty}.

\begin{lemma}
\label{lem:goldstein-graph}
Let \(K\Subset\mathcal X\) be compact and let \(\Phi\) be locally
Lipschitz on \(\mathcal X\). Let \(\delta_j,r_j\geq0\) converge to zero;
the assumptions below on Goldstein subdifferentials concern sufficiently
large indices for which \(K+\delta_j\B_n\subset\mathcal X\).
\begin{enumerate}[label=(\alph*),ref=\alph*,beginpenalty=10000]
\item\label{lem:goldstein-graph:limit} If \(x_j\in K\),
\(\dist(h_j,\partial_{\delta_j}\Phi(x_j))\leq r_j\), and
\((x_j,h_j)\to(x,h)\), then \(h\in\pc\Phi(x)\).
\item\label{lem:goldstein-graph:uniform} If maps \(H_j:K\to\R^n\) satisfy
\[
 \sup_{x\in K}\dist(H_j(x),\partial_{\delta_j}\Phi(x))\leq r_j,
 \qquad \sup_{j,x\in K}\|H_j(x)\|<\infty,
\]
then
\[
 \sup_{x\in K}\dist((x,H_j(x)),\gph\pc\Phi)\longrightarrow0.
\]
\end{enumerate}
\end{lemma}

For the following theorem, fix compact sets
\(K\subset\operatorname{int}Q\Subset\mathcal X\).
Let \(\eta_Q(\sigma)\) and the deterministic bound \(M_\sigma<\infty\)
be as defined in Section~\ref{sec:bridge}.
Define the Clarke stationary set by
\[
 \crit_{\mathrm c}\Phi_\tau:=
 \{x\in\mathcal X:\Phi_\tau\text{ is locally Lipschitz near }x,\
                    0\in\pc\Phi_\tau(x)\}.
\]
At a point in this set, \(\pc\Phi_\tau(x)\) is the Clarke
subdifferential computed on a locally Lipschitz neighborhood.

\begin{theorem}
\label{thm:sa}
Suppose \cref{ass:loc} holds and \(\Phi_\tau\) is locally Lipschitz on
\(\mathcal X\). Consider the iterates generated by
\cref{alg:randomized-penalty} and assume the following.
\begin{enumerate}[label=(\roman*),ref=\roman*,leftmargin=*,nosep,beginpenalty=10000]
\item\label{thm:sa:containment} \(x_k\in K\) and
\(x_k+\delta_k\B_n\subset\operatorname{int}Q\) almost surely for every
\(k\).
\item\label{thm:sa:schedules} The schedules $\{\alpha_k\}$, $\{\sigma_k\}$, $\{\delta_k\}$ are deterministic
and satisfy
\begin{equation*}
\begin{gathered}
 \alpha_k>0,\qquad \alpha_k\to0,\qquad \sum_k\alpha_k=\infty,\qquad
 \sum_k\alpha_k^2M_{\sigma_k}^2<\infty,\\
 \sigma_k\to0,\qquad \delta_k\to0,\qquad
 \eta_Q(\sigma_k)/\delta_k\to0.
\end{gathered}
\end{equation*}
\item\label{thm:sa:accuracy} \(\|\widehat d_k-d_k\|\to0\) almost surely.
\end{enumerate}
Then, almost surely, there exists \(\ell\in\R\) such that
\begin{equation}
 \Phi_\tau(x_k)\to\ell,\qquad
 \acc\{x_k\}\subseteq\crit_{\mathrm c}\Phi_\tau,
 \qquad
 \dist(x_k,\crit_{\mathrm c}\Phi_\tau)\to0.
 \label{eq:sa-conclusion}
\end{equation}
\end{theorem}

\subsection{Parameter schedules and lower-solve accuracy}
\label{sec:bilevel-applications}

Throughout this subsection, fix compact sets
\(K\subset\operatorname{int}Q\Subset\mathcal X\). For the iteration
\eqref{eq:sa-update}, assume that \(x_k\in K\) and
\(x_k+\delta_k\B_n\subset\operatorname{int}Q\) almost surely for every
\(k\). The parameter schedules are deterministic.
Define the lower-solve errors by
\[
 e_{y,k}:=\dist(\widehat y_k,T_{\tau,\sigma_k}(q_k)),\qquad
 e_{z,k}:=\dist(\widehat z_k,S(q_k)).
\]

Suppose \cref{ass:loc,ass:gradient-regularity} hold for \(L=Q\),
\(\sigma_k\to0\), and \(e_{y,k}+e_{z,k}=o(\sigma_k)\) almost surely.
The distance to the complement of \(\operatorname{int}\mathcal A_Q\)
has a positive minimum \(r\) on the compact set
\(Q_Q\subset\operatorname{int}\mathcal A_Q\).
On the probability-one event where every \(q_k\) lies in \(Q\)
and the error condition holds, \cref{ass:loc} puts \(y_k^*,z_k^*\) in
\(Q_Q\) for all sufficiently large \(k\).
The distances \(e_{y,k}\) and \(e_{z,k}\) are eventually less than \(r\),
so \(\widehat y_k,\widehat z_k\in\mathcal A_Q\) by the nearest-point
equalities. For these \(k\), \eqref{eq:inexact-transfer} gives
\begin{equation}
\|\widehat d_k-d_k\|\leq
 \ell_{f,1}e_{y,k}+\frac{\ell_{g,1}}{\sigma_k}(e_{y,k}+e_{z,k})
 \longrightarrow 0.
 \label{eq:inexact-tail}
\end{equation}

The following corollary gives parameter and accuracy conditions for
\cref{thm:sa} under \cref{ass:residual-bound}.

\begin{corollary}
\label{cor:residual-sa}
Suppose \cref{ass:loc,ass:residual-bound} hold.
Assume that the conditions in \cref{ass:gradient-regularity} hold
for \(L=Q\) and that \(e_{y,k}+e_{z,k}=o(\sigma_k)\) almost surely.
Then, \eqref{eq:sa-conclusion} holds almost surely if
\[
 \alpha_k>0,\qquad \sum_k\alpha_k=\infty,\qquad
 \sum_k\alpha_k^2<\infty,\qquad
 \alpha_k\to0,\quad \delta_k\to0,\quad
 \sigma_k/\delta_k\to0.
\]
\end{corollary}

\begin{proof}
Cover \(K\) with finitely many open balls of radii \(r_i>0\)
whose concentric closed balls of radii \(3r_i\) lie in
\(\operatorname{int}Q\). Let \(U\) be the union of the open balls of radii
\(3r_i\) and \(Q'\) the union of the closed balls of radii \(2r_i\).
Then \(U\) is definable and \(K\subset\operatorname{int}Q'\), with \(Q'\Subset U\).
On \(U\), \cref{ass:loc,ass:gradient-regularity} hold on every compact
\(L\Subset U\) with the sets and constants for \(Q\), since \(L\subset Q\).
\Cref{ass:residual-bound} restricts to \(U\) as well.
Thus \cref{thm:deterministic-field} gives local Lipschitz continuity of
\(\Phi_\tau\) on \(U\). By \cref{prop:residual-envelope} for \(Q'\),
\(\eta_{Q'}(\sigma_k)\leq C_{Q'}\sigma_k\), and we may take
\(M_{\sigma_k}=G_{Q'}\) for all sufficiently large \(k\).
The parameter conditions give
\(\sigma_k=(\sigma_k/\delta_k)\delta_k\to0\),
\(\eta_{Q'}(\sigma_k)/\delta_k\to0\), and
\(\sum_k\alpha_k^2G_{Q'}^2<\infty\).
The direction error tends to zero almost surely by \eqref{eq:inexact-tail}.
For all large \(k\), \(\delta_k<\min_i r_i\), so
\(x_k+\delta_k\B_n\subset\operatorname{int}Q'\) whenever \(x_k\in K\).
Apply \cref{thm:sa} on \(U\) to this tail with compact sets \(K,Q'\)
and the original filtration reindexed along the tail.
The Clarke subdifferentials computed on \(U\) and on \(\mathcal X\)
agree at points of \(U\) where \(\Phi_\tau\) is locally Lipschitz.
The stationary set on \(U\) is therefore contained in
\(\crit_{\mathrm c}\Phi_\tau\) on \(\mathcal X\), so convergence of
the distance to the former gives convergence of the distance to the latter.
This yields \eqref{eq:sa-conclusion}.
\end{proof}

Using \eqref{eq:generic-sample}, the following theorem gives parameter
and accuracy conditions for \cref{thm:sa}.

\begin{theorem}
\label{thm:residual-free}
Suppose \cref{ass:loc} holds and \(\Phi_\tau\) is locally Lipschitz. For
inexact global solves, additionally assume that the conditions in
\cref{ass:gradient-regularity} hold for \(L=Q\). Then, \eqref{eq:sa-conclusion} holds almost surely if
\begin{equation*}
\begin{gathered}
 \alpha_k>0,\qquad \alpha_k\to0,\qquad \sum_k\alpha_k=\infty,\qquad
 \sum_k\frac{\alpha_k^2}{\sigma_k^2}<\infty,\\
 \sigma_k,\delta_k\to0,\qquad
 \eta_Q(\sigma_k)/\delta_k\to0,\qquad
 (e_{y,k}+e_{z,k})/\sigma_k\to0
 \quad\text{almost surely}.
\end{gathered}
\end{equation*}
\end{theorem}

\begin{proof}
By \eqref{eq:generic-sample}, we may take \(M_{\sigma_k}=M_x+2M_g/\sigma_k\). Since \(\sigma_k\to0\), we have \(M_{\sigma_k}\leq(M_x+2M_g)/\sigma_k\) for all sufficiently large \(k\).
Thus the weighted squared bounds are summable on this tail by
\(\sum_k\alpha_k^2/\sigma_k^2<\infty\).
For inexact solves, \eqref{eq:inexact-tail} gives
\(\|\widehat d_k-d_k\|\to0\) almost surely. For exact solves, the nearest
reference points are the outputs themselves, so \(\widehat d_k=d_k\).
The schedule and containment conditions hold on the tail, so applying
\cref{thm:sa} to that tail gives \eqref{eq:sa-conclusion}.
\end{proof}

\begin{example}
\label{ex:nonpersistent}
Consider the bilevel problem \eqref{eq:bilevel-model} with
\(\mathcal X=\R\), \(Y=[-1,1]\times\R\), and objectives
\[
 g(x,(y,v))=xy+\tfrac12v^2,
 \qquad
 f(x,(y,v))=x^2+xy+(1+y)v.
\]
For \(\tau=\pm1\) the hyperobjective
\(\Phi_\tau(x)=x^2-|x|\) is locally Lipschitz.
For \(x>0\), \(S(x)=\{(-1,0)\}\).
For every fixed \(\gamma>0\) and all sufficiently small \(x>0\),
\(\|G_\gamma^g(x,(1,0))\|=x\) and
\(\dist((1,0),S(x))=2\).
Since \((1,0)\in S(0)\), \cref{ass:residual-bound} would require
\(2\leq\kappa_Lx\) for all sufficiently small \(x>0\),
which is impossible.
The sets \(S(x)\) and \(T_{\tau,\sigma}(x)\) satisfy \cref{ass:loc}.
Direct minimization gives \(\eta_Q(\sigma)\leq2\sigma\) on every
compact \(Q\subset\R\), with equality when \(0\in Q\), for \(0<\sigma<1\).
Since \(\nabla_xg=y\) and \(\nabla_xf=2x+y\),
\cref{ass:gradient-regularity} holds.
Consider inexact lower solves satisfying
\(e_{y,k}+e_{z,k}=o(\sigma_k)\) almost surely, and choose
\(\alpha_k=(k+2)^{-1}\),
\(\sigma_k=(k+2)^{-1/4}\), and
\(\delta_k=(k+2)^{-1/8}\).
Then \(\sum_k\alpha_k^2/\sigma_k^2<\infty\) and
\(\eta_Q(\sigma_k)/\delta_k\to0\).
Under the compact-containment conditions stated at the beginning of
this subsection, \cref{thm:residual-free} yields
\eqref{eq:sa-conclusion}.

For \(0<\sigma<1\), set \(a:=\sigma^2/(1+\tau\sigma)\) and define
exact selections
\[
 z^{\mathrm{ex}}(q)=
 \begin{cases}(1,0),&q\leq0,\\(-1,0),&q>0,\end{cases}
 \quad
 y^{\mathrm{ex}}_{\tau,\sigma}(q)=
 \begin{cases}(1,-2\tau\sigma),&q\leq a,\\(-1,0),&q>a.\end{cases}
\]
Write \(d^{\mathrm{ex}}_{\tau,\sigma}(q):=
 d_{\tau,\sigma}(q;y^{\mathrm{ex}}_{\tau,\sigma}(q),z^{\mathrm{ex}}(q))\).
For \(q=\delta U\), \(U\sim\operatorname{Unif}[-1,1]\), the direction equals
\(2q-\operatorname{sign}(q)\) except on \(0<q\leq a\), where it is
\(2q+1+2\tau/\sigma\). As \(\delta\to0\) and \(\sigma/\delta\to0\),
we have \(a<\delta\) eventually. The mean is \(\tau\sigma/\delta\), which tends to \(0=\nabla(\Phi_\tau)_\delta(0)\), whereas the exceptional interval has
probability \(a/(2\delta)\) and contributes asymptotically \(2/\delta\)
to the second moment. The direction is uniformly bounded off this interval,
so its variance is asymptotic to \(2/\delta\). This illustrates the distinct
bias and noise conditions in \cref{thm:residual-free}.
\end{example}

\subsection{Proofs of Section~\ref{sec:randomized-correction}}
\label{sec:section5-proofs}

\begin{proof}[Proof of \Cref{thm:bridge}]
Fix a sufficiently small \(\sigma>0\) and an admissible center \(x\).
Choose \(\rho>0\) with \(B':=x+(\delta+\rho)\B_n\subset\operatorname{int}Q\).
For each of \(\Psi_{\tau,\sigma}\) and \(\Phi_\tau\), cover \(B'\) by
finitely many Lipschitz neighborhoods. Partitioning each segment in \(B'\)
using a Lebesgue number of this cover gives a Lipschitz constant \(L_H\)
on \(B'\) for either function \(H\). Composing \(H\) with the
nonexpansive projection onto \(B'\) gives a globally Lipschitz
extension. The ball averages agree near \(x\) and the Clarke
subdifferentials agree on \(x+\delta\B_n\), since this ball
lies in the interior of \(B'\).
The gradient averaging formula and Goldstein inclusion
\cite[Theorem~3.1 and Appendix~C of the supplement]{LinZhengJordan2022} give
\[
\nabla F_{\sigma,\delta}(x)
 =\frac{1}{v_n\delta^n}
   \int_{x+\delta\B_n}\nabla\Psi_{\tau,\sigma}(q)\,dq,
 \qquad
 \nabla(\Phi_\tau)_\delta(x)\in\partial_\delta\Phi_\tau(x).
\]
The uniform query avoids the null set in
\cref{prop:value-oracle}(\ref{prop:value-oracle:oracle}) almost surely.
Since the oracle identity holds outside this set for every exact pair,
the integral equals \(h_{\sigma,\delta}(x)\), and
\(\|h_{\sigma,\delta}(x)\|\le M_\sigma\) by the direction bound.
For two admissible centers \(x,x'\), subtract the integrals and bound the
integrand on their symmetric difference by \(M_\sigma\).
The bound on the \(L^1\) distance between translated uniform ball densities
\cite[eqs.~(38)--(39) in the arXiv version]{YousefianNedicShanbhag2012}
then gives
\[
\|h_{\sigma,\delta}(x)-h_{\sigma,\delta}(x')\|
 \leq \frac{c_nM_\sigma}{\delta}\|x-x'\|.
\]
In particular, \(F_{\sigma,\delta}\) is continuously differentiable
on the set of admissible centers.

Set \(e=\Psi_{\tau,\sigma}-\Phi_\tau\) and \(\eta=\eta_Q(\sigma)\).
Write \(e_\delta\) for the ball average of \(e\), and let \(W\) be
uniform on \(\mathbb S^{n-1}\). Linearity and the Goldstein
inclusion give
\(\dist(h_{\sigma,\delta}(x),\partial_\delta\Phi_\tau(x))
\le\|\nabla e_\delta(x)\|=\|h_{\sigma,\delta}(x)-\nabla(\Phi_\tau)_\delta(x)\|\).
The ball-to-sphere gradient formula
\cite[Lemma~2.1]{FlaxmanKalaiMcMahan2005} applies to the difference of the
two extensions above, whose ball average agrees with \(e_\delta\) near
\(x\). Since \(\mathbb EW=0\) and \(|e(q)+\tau\eta/2|\le\eta/2\) on \(Q\)
by \eqref{eq:value-envelope}, every unit vector \(u\) satisfies
\[
|\langle\nabla e_\delta(x),u\rangle|
 =\frac n\delta
 \bigl|\mathbb E[(e(x+\delta W)+\tau\eta/2)\langle W,u\rangle]\bigr|
 \le\frac{n\eta}{2\delta}\mathbb E|W_1|
 =\frac{c_n\eta}{2\delta},
\]
where \(\mathbb E|\langle W,u\rangle|=\mathbb E|W_1|\) by rotational
invariance. Taking the supremum over unit vectors proves
\eqref{eq:bridge-goldstein}.
\end{proof}

\begin{proof}[Proof of \Cref{lem:goldstein-graph}]
\emph{Part (\ref{lem:goldstein-graph:limit}).}
Since \(\Phi\) is locally Lipschitz, its Clarke subdifferential
mapping is upper semicontinuous
\cite[Proposition~2.1.5]{Clarke1990}.
Fix \(\varepsilon>0\). By upper semicontinuity of \(\pc\Phi\),
there exists \(\rho>0\) such that
\(\pc\Phi(q)\subseteq\pc\Phi(x)+\varepsilon\B_n\)
whenever \(\|q-x\|<\rho\).
For all sufficiently large \(j\), we have
\(\|x_j-x\|+\delta_j<\rho\), so this inclusion holds for every
\(q\) satisfying \(\|q-x_j\|\leq\delta_j\).
Since \(\pc\Phi(x)+\varepsilon \B_n\) is closed and convex, the definition
of the Goldstein subdifferential yields
\[
 \partial_{\delta_j}\Phi(x_j)
 \subseteq\pc\Phi(x)+\varepsilon\B_n.
\]
Hence \(\dist(h_j,\pc\Phi(x))\leq r_j+\varepsilon\).
Letting \(j\to\infty\) and then \(\varepsilon\downarrow0\)
gives \(h\in\pc\Phi(x)\).

\emph{Part (\ref{lem:goldstein-graph:uniform}).}
Suppose the conclusion fails. Then there are \(\varepsilon>0\),
a subsequence, and points \(x_j\in K\) such that
\[
 \dist((x_j,H_j(x_j)),\gph\pc\Phi)\geq\varepsilon.
\]
Passing to a subsequence if necessary gives \((x_j,H_j(x_j))\to(x,h)\).
Applying part (\ref{lem:goldstein-graph:limit}) with \(h_j=H_j(x_j)\) gives
\(h\in\pc\Phi(x)\), which yields contradiction.
\end{proof}

\begin{proof}[Proof of \Cref{thm:sa}]
The assumptions on \(f\), \(g\), and \(Y\) imply that
\(\Phi_\tau\) is definable.
Set \(h_k:=h_{\sigma_k,\delta_k}(x_k)\),
\(\xi_k:=d_k-h_k\), and \(a_k:=\widehat d_k-d_k\), so that
\(\widehat d_k=h_k+\xi_k+a_k\).
On a sufficiently late tail, by \cref{thm:bridge} and the bound
\(\|d_k\|\leq M_{\sigma_k}\),
\[
\begin{gathered}
 \mathbb E[\xi_k\mid\mathcal F_k]=0,\quad
 \mathbb E[\|\xi_k\|^2\mid\mathcal F_k]\leq M_{\sigma_k}^2,\quad
 \dist(h_k,\partial_{\delta_k}\Phi_\tau(x_k))
 \leq r_k:=\frac{c_n\eta_Q(\sigma_k)}{2\delta_k}\to0.
\end{gathered}
\]
Condition (\ref{thm:sa:schedules}) implies
\(\alpha_kM_{\sigma_k}\to0\).
By the martingale convergence theorem, the same condition
and the conditional moment bounds above ensure that
\(\sum_k\alpha_k\xi_k\) converges almost surely.
Condition (\ref{thm:sa:accuracy}) gives
\(\|a_k\|\to0\) almost surely.
Local Lipschitz continuity of \(\Phi_\tau\), compactness of \(K\),
and \(\delta_k\to0\) ensure that the Goldstein subdifferentials
above are uniformly bounded for all sufficiently large \(k\).
The distance estimate therefore implies that \(\{ h_k\}\) is bounded.

Fix a sample path on which the preceding almost-sure statements
hold. Every convergent subsequence of \(\{(x_k,h_k)\}\) has its limit in
\(\gph\pc\Phi_\tau\) by \cref{lem:goldstein-graph}(\ref{lem:goldstein-graph:limit})
and the bound \(r_k\to0\). A subsequence at positive distance from this
graph would admit a further subsequence converging in the compact
product of \(K\) and a closed ball containing \(\{h_k\}\). Its limit would
belong to the graph, contradicting the distance bound.
Thus we can choose \((\bar x_k,v_k)\in\gph\pc\Phi_\tau\) with
\(\|(\bar x_k,v_k)-(x_k,h_k)\|
\le\dist((x_k,h_k),\gph\pc\Phi_\tau)+1/(k+1)\to0\).
Set \(b_k=\bar x_k-x_k\).

Take a semialgebraic \(C^1\) cutoff \(\chi\) equal to one near \(K\)
and compactly supported in \(\mathcal X\), using the construction in the
proof of \cref{cor:deterministic-convergence}. The zero extension \(F\) of
\(\chi\Phi_\tau\) is definable and locally Lipschitz on \(\R^n\).
Set \(\mathcal E=-\pc F\).
The Clarke subdifferential has a closed graph and nonempty compact convex
values \cite[Propositions~2.1.2 and~2.1.5]{Clarke1990}.
It is uniformly bounded on the support by local Lipschitz continuity
and a finite cover, and equals \(\{0\}\) off that support.
Since \(b_k\to0\) and \(K\) lies at positive distance from the complement
of the neighborhood where \(\chi=1\), \(-v_k\in\mathcal E(\bar x_k)\)
for all sufficiently large \(k\).

Set \(u_k=v_k-h_k-a_k\to0\) and
\(U_{k+1}=u_k-\xi_k+(b_{k+1}-b_k)/\alpha_k\).
The update gives
\(\bar x_{k+1}-\bar x_k-\alpha_k U_{k+1}=-\alpha_kv_k
\in\alpha_k\mathcal E(\bar x_k)\) on the tail.
For every \(T>0\) and every \(m>k\) with
\(\sum_{i=k}^{m-1}\alpha_i\le T\),
\[
\left\|\sum_{i=k}^{m-1}\alpha_iU_{i+1}\right\|
 \leq \sup_{j>k}\left\|\sum_{i=k}^{j-1}\alpha_i\xi_i\right\|
   +T\sup_{i\ge k}\|u_i\|+2\sup_{i\ge k}\|b_i\|
 \longrightarrow0.
\]
Here the first term tends to zero by convergence of the martingale
series, and the last term bounds the telescoping contribution \(b_m-b_k\).
Thus \(\alpha_k\to0\), \(\sum_k\alpha_k=\infty\), the boundedness of
\(\{\bar x_k \}\), and the window estimate verify
\cite[Proposition~1.3]{BenaimHofbauerSorin2005} with
\(\gamma_{k+1}=\alpha_k\).
The affine interpolation of the tail is a bounded perturbed solution of
\(\dot x\in\mathcal E(x)\).
Adjacent nodes are at distance at most
\(\alpha_k(M_{\sigma_k}+\|a_k\|)+\|b_{k+1}-b_k\|\to0\).
Each point of an interpolating segment is at most this distance from
its initial node, and the node times tend to infinity. The interpolation
thus has limit set \(\acc\{\bar x_k\}=\acc\{x_k \}=:\Omega\subset K\),
where the equality of node accumulation sets uses \(b_k\to0\).
By \cite[Theorem~3.6]{BenaimHofbauerSorin2005}, \(\Omega\) is internally
chain transitive for \(\mathcal E\).

Since \(F\) is definable and locally Lipschitz, its graph admits a
Whitney \(C^1\) stratification. The Clarke chain rule
\cite[Theorem~5.8]{DavisEtAl2020} gives conservativity of \(\pc F\)
for \(F\). The field is definable
\cite[Remark~8]{BoltePauwels2021}, so
the set of values \(F(\Lambda)\) for \(\Lambda:=\{x:0\in\pc F(x)\}\) is finite
\cite[Theorem~5]{BoltePauwels2021}.
For every solution \(\gamma\) of \(\dot\gamma\in-\pc F(\gamma)\) and every
\(t\ge0\), \cite[Lemma~5.2]{DavisEtAl2020} gives
\[
F(\gamma(t))-F(\gamma(0))=-\int_0^t\|\dot\gamma(r)\|^2\,dr.
\]
If \(\gamma(0)\notin\Lambda\), equality of the values at a positive
time \(t\) would force \(\dot\gamma=0\) almost everywhere on \([0,t]\).
Absolute continuity would make this trajectory constant on \([0,t]\),
which would give \(0\in\pc F(\gamma(0))\) by the inclusion.
Thus \(F\) is a Lyapunov function for \(\Lambda\) on \(\R^n\), and
\cite[Proposition~3.27]{BenaimHofbauerSorin2005} yields
\(\Omega\subseteq\Lambda\) and constancy of \(F\) on \(\Omega\).
Since \(F=\Phi_\tau\) near \(K\), \(\Omega\subseteq\crit_{\mathrm c}\Phi_\tau\)
and \(\Phi_\tau\) has a common value \(\ell\) on \(\Omega\).
Any subsequence with values bounded away from \(\ell\), or distances to
\(\crit_{\mathrm c}\Phi_\tau\) bounded away from zero, has a further subsequence
converging in \(K\) to \(x_*\in\Omega\). This contradicts continuity in the
first case and \(\dist(x_k,\crit_{\mathrm c}\Phi_\tau)\le\|x_k-x_*\|\) along
the further subsequence in the second. This proves \eqref{eq:sa-conclusion}.
\end{proof}

\section{Iteration complexity of the randomized penalty algorithm}
\label{sec:finite-guarantees}

This section establishes iteration complexity bounds under
semialgebraic assumptions, with accuracy measured by the
expected distance to the Clarke stationary set of \(\Phi_\tau\).
The proof proceeds through Goldstein stationarity estimates that also
hold under more general conditions.

We consider \(T\) iterations of \cref{alg:randomized-penalty}
with fixed parameters \(\sigma,\delta,\alpha>0\).
The output is \(x_R\), where \(R\) is uniformly distributed on
\(\{0,\ldots,T-1\}\) and independent of all randomness used
to generate the iterates.
We use the sampling scheme and measurability assumptions specified
in Section~\ref{sec:sa-framework}.
For an open set \(\mathcal O\subseteq\mathcal X\), write
\(\mathcal C_\tau:=\{x\in\mathcal O:0\in\pc\Phi_\tau(x)\}\)
for the Clarke stationary set and, for \(\delta\geq0\), define
\begin{equation*}
 r_\delta(x):=\dist(0,\partial_\delta\Phi_\tau(x)),
 \qquad r_0(x)=\dist(0,\pc\Phi_\tau(x)).
\end{equation*}
For a prescribed accuracy \(\varepsilon>0\), 
we bound the number
of iterations \(T\) to ensure
\begin{equation}
 \mathbb E\dist(x_R,\mathcal C_\tau)\leq\varepsilon.
 \label{eq:penalty-clarke-target}
\end{equation}
This iteration bound excludes the internal cost of computing the
approximate global lower solutions.
Recall from Section~\ref{sec:bridge} that
\(c_n=2v_{n-1}/v_n =\Theta(\sqrt n)\).

\begin{theorem}
\label{thm:penalty-complexity}
Assume \cref{ass:loc}. Fix compact sets \(Q\Subset\mathcal O\) and
\(K\subset\operatorname{int}Q\), with \(K\) semialgebraic.
Suppose that \(\Phi_\tau\) is locally Lipschitz on \(\mathcal O\) and
semialgebraic on a neighborhood of \(Q\).
For the parameter choices below, assume that each finite run satisfies
\(x_0,\ldots,x_T\in K\) almost surely and that
\(\|\widehat d_k-d_k\|\leq\beta\) almost surely for \(0\leq k<T\), with the
same \(K,Q\) for all requested accuracies.
Then there exists an exponent \(\theta\in(0,1]\), depending on
\(\Phi_\tau\) and \(K\) but independent of \(\varepsilon\),
such that the following statements hold.
\begin{enumerate}[label=(\roman*),ref=\roman*]
\item\label{thm:penalty-complexity:residual-bound}
Suppose \cref{ass:gradient-regularity,ass:residual-bound} hold.
For sufficiently small \(\varepsilon>0\), suitable choices of
\(\sigma,\delta,\alpha\), and \(\beta\) ensure
\eqref{eq:penalty-clarke-target} with
\(
 T=O(c_n\varepsilon^{-5/\theta}).
\)

\item\label{thm:penalty-complexity:value-modulus} Suppose that there are \(A,a>0\) such that
\(\eta_Q(\sigma)\leq A\sigma^a\) for all sufficiently small
\(\sigma>0\).
For sufficiently small \(\varepsilon>0\), suitable choices of
\(\sigma,\delta,\alpha\), and \(\beta\) ensure
\eqref{eq:penalty-clarke-target} with
\(
 T=O\!\left(\varepsilon^{-\max\{5,\,4+2/a\}/\theta}\right),
\)
where the constant in part~(ii) may depend on the dimension and the
definable problem family.

\end{enumerate}
\end{theorem}

\begin{proof}
Choose \(\rho>0\) such that \(K+\rho\B_n\subset\operatorname{int}Q\).
Let \(L_\Phi\geq1\) bound \(\|\nabla\Phi_\tau\|\) almost everywhere on \(Q\)
and \(M_\sigma\geq1\) bound the exact directions there. We first bound their
averaged second moment. Write \(e_\sigma=\Psi_{\tau,\sigma}-\Phi_\tau\).
By definability and uniform cell decomposition
\cite[Chapter~3]{VanDenDries1998}, there is an integer \(N_*\), independent
of \(\sigma\) and the line, bounding the number of monotonicity intervals
of \(e_\sigma\) on any coordinate-line chord of an admissible query ball.
Indeed, the sets on which the one-dimensional derivatives are positive,
negative, zero, or undefined are definable families; their fibers have
uniformly bounded numbers of components. These partitions can be taken
on the domain of \(e_\sigma\) before restriction to the chord, so \(Q\) need
not be definable. On each chord the restriction is absolutely continuous; its derivative
is defined almost everywhere and has a constant sign on each monotonicity
interval. Its range has length at most \(\eta_Q(\sigma)\) by \eqref{eq:value-envelope}.
Thus its total variation is at most \(N_*\eta_Q(\sigma)\). Integrating
along the chords and using Fubini's theorem gives, for
\(q=x+\delta U\), \(U\sim\operatorname{Unif}(\B_n)\), and
\(x+\delta\B_n\subset\operatorname{int}Q\),
\[
 \mathbb E\|\nabla e_\sigma(q)\|
 \leq\sum_{i=1}^n\mathbb E|\partial_i e_\sigma(q)|
 \leq\frac{nN_*c_n\eta_Q(\sigma)}{2\delta}.
\]
Here the bound for each coordinate follows by integrating over the
\((n-1)\)-dimensional projection of the ball, of volume
\(v_{n-1}\delta^{n-1}\). By \cref{prop:value-oracle}(\ref{prop:value-oracle:oracle}),
\(d=\nabla\Psi_{\tau,\sigma}(q)\) almost surely for any exact pair, so
\(\|\nabla e_\sigma(q)\|\leq M_\sigma+L_\Phi\) almost surely. Hence
\begin{equation*}
 \mathbb E\|d\|^2\leq 2L_\Phi^2+
 \frac{nN_*c_n(M_\sigma+L_\Phi)\eta_Q(\sigma)}{\delta}.
\end{equation*}

Set \(H_\delta=(\Phi_\tau)_\delta\), \(b=c_n\eta_Q(\sigma)/(2\delta)\),
\(\mathcal L=c_n L_\Phi/\delta\), and
\(\Delta=\max_Q\Phi_\tau-\min_Q\Phi_\tau\).
The gradient-averaging argument in the proof of \cref{thm:bridge} gives
\(\nabla H_\delta(x)\in\partial_\delta\Phi_\tau(x)\) and the Lipschitz
constant \(\mathcal L\) for \(\nabla H_\delta\) on the admissible centers.
By \eqref{eq:bridge-goldstein} and the inexactness condition,
\(\|\mathbb E[\widehat d_k\mid\mathcal F_k]-\nabla H_\delta(x_k)\|
\leq b+\beta\). Let \(V\) bound
\(\mathbb E[\|\widehat d_k\|^2\mid\mathcal F_k]\) uniformly in \(k\).
For \(0<\delta<\rho\) and \(\alpha(M_\sigma+\beta)\leq\rho-\delta\),
the entire update segment is admissible. The descent lemma and Young's
inequality yield
\[
 \begin{aligned}
 \mathbb E[H_\delta(x_{k+1})\mid\mathcal F_k]
 &\leq H_\delta(x_k)-\tfrac\alpha2\|\nabla H_\delta(x_k)\|^2
 +\tfrac\alpha2(b+\beta)^2+\tfrac{\mathcal L\alpha^2}{2}V.
 \end{aligned}
\]
Summing, using \(r_\delta(x)\leq\|\nabla H_\delta(x)\|\) and Jensen's
inequality, gives
\[
 \mathbb E r_\delta(x_R)\leq
 \left(\frac{2\Delta}{\alpha T}+(b+\beta)^2+\mathcal L\alpha V\right)^{1/2}.
\]
For sufficiently small \(\zeta>0\), take \(\delta=\zeta/2\),
\(\beta=\zeta/4\), and choose \(\sigma\) so that \(b\leq\zeta/4\).
In case~(\ref{thm:penalty-complexity:residual-bound}), set
\(\sigma=\zeta^2/[4c_n(1+C_Q)]\); \cref{prop:residual-envelope} yields
\(b\leq\zeta/4\), \(M_\sigma=O(1)\), and we may take \(V=O(1)\),
\(V\geq1\), from the pointwise bound.
In case~(\ref{thm:penalty-complexity:value-modulus}), set
\(\sigma=(\zeta^2/(4c_nA))^{1/a}\), which also gives \(b\leq\zeta/4\).
Since \(\|\widehat d_k\|^2\leq2\|d_k\|^2+2\beta^2\), the averaged
bound above allows \(V=C_*(1+M_\sigma\zeta)\) for a constant
\(C_*\geq1\) independent of \(\sigma,\delta,\zeta\).
In either case choose \(\alpha=c_\alpha\zeta^3/(c_nV)\) and
\(T=\lceil C_Tc_n V\zeta^{-5}\rceil\) with \(c_\alpha>0\) sufficiently
small and \(C_T>0\) sufficiently large, independent of \(\zeta\).
The step-containment condition holds for small \(\zeta\), since
\(\alpha(M_\sigma+\beta)=O(\zeta^3)\) in case~(i) and
\(O(\zeta^2)\) in case~(ii). The preceding estimate yields
\(\mathbb E r_\delta(x_R)\leq\zeta\).
The iteration count is \(O(c_n\zeta^{-5})\) in case~(i). In case~(ii),
using \(M_\sigma=O(1+\sigma^{-1})\) from
\cref{prop:value-oracle}(\ref{prop:value-oracle:oracle}), it is
\(O(\zeta^{-\max\{5,\,4+2/a\}})\) for the fixed problem and dimension.
Let \(\zeta_j\downarrow0\) and set \(\delta_j=\zeta_j/2\).
The preceding expectation bounds give points \(p_j\in K\) satisfying
\(r_{\delta_j}(p_j)\leq2\zeta_j\).
Compactness of \(K\) gives a subsequence \(p_j\to\bar p\in K\).
Applying \cref{lem:goldstein-graph}(\ref{lem:goldstein-graph:limit}) with \(h_j=0\) yields
\(0\in\pc\Phi_\tau(\bar p)\).
Thus \(C_K:=\mathcal C_\tau\cap K\) is nonempty.
The closed-graph property of \(\pc\Phi_\tau\) makes \(C_K\)
closed in \(K\) and therefore compact.
To convert the Goldstein residual bound into a bound on the distance
to the Clarke stationary set, fix \(0<\bar\delta<\rho\) and define
\(\psi(x,\delta):=r_\delta(x)+\delta\).
The Clarke graph over \(K+\bar\delta\B_n\) is compact and semialgebraic.
Carath\'eodory's theorem gives finite convex-combination representations
of the Goldstein subgradients. These representations and semialgebraic
projection imply that \((x,\delta)\mapsto r_\delta(x)\) is semialgebraic.
Compactness of the Clarke graph ensures lower semicontinuity by taking
limits in these representations.
Thus \(\psi\) is lower semicontinuous and semialgebraic on
\(K\times[0,\bar\delta]\), with zero set \(C_K\times\{0\}\).
Applying \cite[Lemma~3.2]{LeePham2022} to  \(\psi\) and 
\(\varphi(x,\delta):=\dist(x,C_K)\) 
yields constants \(C>0\) and \(\theta\in(0,1]\) such that
\(
 \dist(x,C_K)\leq C[r_\delta(x)+\delta]^\theta.
\)
Since \(C_K\subseteq\mathcal C_\tau\), for all \(x\in K\) and
\(0\leq\delta\leq\bar\delta\), we obtain
\begin{equation}
 \dist(x,\mathcal C_\tau)
 \leq C\bigl(r_\delta(x)+\delta\bigr)^\theta.
 \label{eq:penalty-clarke-distance}
\end{equation}
Since \(\mathbb E r_\delta(x_R)\leq\zeta\) and \(\delta=\zeta/2\),
Jensen's inequality gives
\(\mathbb E\dist(x_R,\mathcal C_\tau)
 \leq C\bigl(\mathbb E r_\delta(x_R)+\delta\bigr)^\theta
 \leq C(2\zeta)^\theta\).
Taking \(\zeta=\tfrac12(\varepsilon/C)^{1/\theta}\) gives
\eqref{eq:penalty-clarke-target}.
Substituting this value of \(\zeta\) into the iteration bounds above
yields the complexity bounds in (\ref{thm:penalty-complexity:residual-bound}) 
and (\ref{thm:penalty-complexity:value-modulus}).
\end{proof}

Without the semialgebraic assumptions, the preceding proof shows
that, to obtain \(\mathbb E r_\delta(x_R)\leq\zeta\)
for sufficiently small \(\zeta>0\) with \(\delta=\zeta/2\),
\(T=O(c_n\zeta^{-5})\) iterations suffice in
case~(\ref{thm:penalty-complexity:residual-bound}),
and \(T=O(\zeta^{-\max\{5,\,4+2/a\}})\) iterations suffice in
case~(\ref{thm:penalty-complexity:value-modulus}), for fixed problem and dimension.

\section{Numerical experiments}
\label{sec:experiments}

We compare the
penalty iteration analyzed in
\cref{cor:deterministic-convergence}
with Algorithm~\ref{alg:randomized-penalty}
in two experiments.
Algorithm~\ref{alg:randomized-penalty}
uses either \(\delta_k=\sigma_k\) or
\(\delta_k=\sqrt{\sigma_k}\).
The latter choice gives \(\sigma_k/\delta_k\to0\).
We report function values or gradient norms for the hyperobjective \(\Phi_\tau\).

\subsection{Numerical illustration of the counterexample}
We use the instances in \eqref{eq:trap-data} to compare the
penalty iteration analyzed in
\cref{cor:deterministic-convergence} with
Algorithm~\ref{alg:randomized-penalty}.
Both lower solutions are computed exactly using their explicit formulas.

For each \(\tau\in\{-1,1\}\), we use random seeds 0--19 and six
initial points \(x_0=(\tau v_0,w_0)\), where
\(v_0\in\{0.03,0.20,0.48\}\) and \(w_0\in\{0,0.7\}\).
All combinations of initial point and random seed are tested,
giving 120 runs per method for each instance.
We perform 20,000 iterations per run and set
\(\sigma_k=(k+2)^{-1}\) and \(\alpha_k=\sigma_k/2\),
as in \cref{thm:trap}.
For each random seed, the runs with \(\delta_k=\sigma_k\) and
\(\delta_k=\sqrt{\sigma_k}\) use the same sequence \( \{U_k\}\).
We report the gradient norm \(\|\nabla\Phi_\tau(x_k)\|\)
of the hyperobjective given in \eqref{eq:trap-target}.

\begin{figure}[!ht]
\centering
\includegraphics[width=.98\linewidth]{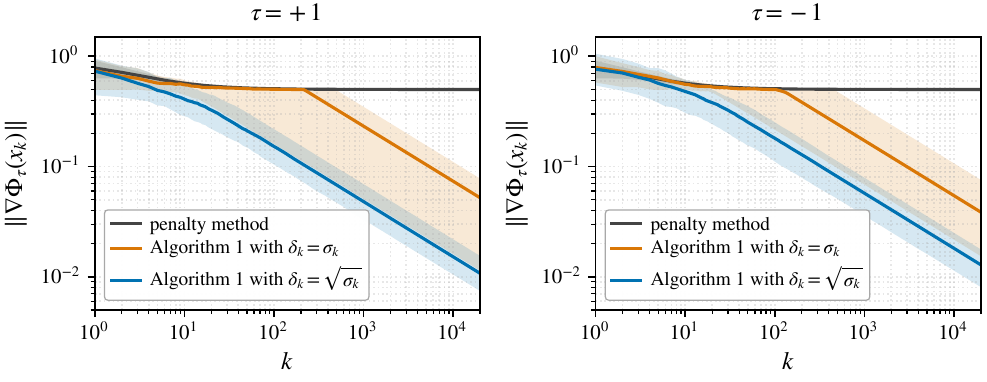}
\caption{Numerical results for the counterexample in \cref{thm:trap}.
The left and right panels correspond to \(\tau=+1\) and \(\tau=-1\),
respectively. For each method, curves show medians over 120 runs
(six initial points and 20 random seeds), with shaded bands indicating
the 10th--90th percentiles.}
\label{fig:trap}
\end{figure}

\Cref{fig:trap} reproduces the deterministic failure established in
\cref{thm:trap}. With \(\alpha_k=\sigma_k/2\), the penalty iteration approaches a point that is not Clarke stationary despite exact
lower solves. In contrast, Algorithm~\ref{alg:randomized-penalty} with
\(\delta_k=\sqrt{\sigma_k}\) substantially reduces the gradient norm.

\FloatBarrier

\subsection{Learning from group-level means}

We consider a learning task in which individual features and
group-level label means are available, but most individual
labels are unobserved \cite{ZhangEtAl2020Aggregate}.
We construct a controlled task using California Housing data
\cite{PaceBarry1997}, with a small clean labeled sample and
noisy group means for the remaining observations.
Since group means may not uniquely determine individual labels,
we adopt the pessimistic formulation \eqref{eq:bilevel-model}
with \(\tau=-1\), which evaluates the worst-case upper loss
over all global lower-level minimizers.

Here \(\mathcal X=\R^{281}\) and \(Y=[0,1]^N\).
The upper variable \(x=(w,\eta)\in\R^{265}\times\R^{16}\)
contains predictor weights \(w\) and parameters \(\eta\)
for correcting group means.
The lower variable \(y\) represents latent labels for the weakly
supervised observations.
Let \(A\in\R^{N\times265}\) and \(C\in\R^{M\times265}\) be the feature
matrices for the weak and clean samples, with clean targets \(c\in\R^M\).
For each bag \(b\) of size \(m\), \(r_b\) denotes its released mean and
\(\iota(b)\) its correction group. The calibrated means and objectives are
\begin{align*}
 f(x,y)&=\frac{\|Aw-y\|^2}{2N}+\frac{2\|Cw-c\|^2}{2M}
          +\frac{10^{-4}}2\|w\|^2+\frac{0.002}2\|\eta\|^2,\\
 g(x,y)&=\frac1{2N}\sum_{b=1}^{320}
             \frac{(\sum_{i\in b}y_i-mq_b(x))^2}{m},\quad    q_b(x) =r_b+0.2\tanh(\eta_{\iota(b)}) .
\end{align*}
The lower objective \(g\) fits latent labels to the calibrated
group means. The upper objective \(f\) combines prediction
losses on the latent labels and the clean sample with quadratic
regularization of \(w\) and \(\eta\).
The bounded corrections \(q_b(x)-r_b\) account for possible
systematic bias in the released means.
This model satisfies Assumption~\ref{ass:residual-bound}.
Under the parameter schedules specified below,
Corollary~\ref{cor:deterministic-convergence} applies to the penalty
iteration provided that the lower-level problems are solved exactly
and the iterates remain in a compact set.

We use \(N=16{,}000\) weakly supervised observations in 320 bags of size
\(m=50\) and a disjoint clean sample of \(M=256\) labeled observations.
Targets are normalized to \([0,1]\), and bags are formed using features only.
The predictor uses eight standardized original features, 256 random
Fourier features, and an intercept.
The released means contain a groupwise sinusoidal bias of amplitude
\(0.12\) and independent Gaussian noise with standard deviation \(0.015\).
We initialize \(\eta=0\) and \(w\) by ridge regression on the clean labeled sample,
\(\min_w\|Cw-c\|^2/(2M)+0.005\|w\|^2\).
We use the schedules \(\sigma_k=0.03(1+k/20)^{-1.5}\) and
\(\alpha_k=\alpha_0(1+k/50)^{-0.60}\), where
\(\alpha_0=[\lambda_{\max}(A^\top A/N+2C^\top C/M)
+10^{-4}+0.1]^{-1}\).

We include a two-point zeroth-order method based on evaluations of
\(\Phi_-\) \cite[Algorithm~1]{LinZhengJordan2022}, with radius
\(\sqrt{\sigma_k}\) and step size \(\alpha_k/\sqrt{281}\) selected on
independent pilot seeds.
For the penalty methods, each iteration solves the original and perturbed
lower problems globally. The zeroth-order baseline evaluates \(\Phi_-\)
at two points symmetric about the current iterate.
We solve the perturbed lower problem
\(\min_{y\in Y}[g(x,y)-\sigma f(x,y)]\) globally by sorting predictor
scores and exhaustively scanning the resulting scalar quadratic pieces.
For the original lower problem \(\min_{y\in Y}g(x,y)\), we obtain a global
minimizer \(z\) by setting \(z_i=\Pi_{[0,1]}(q_b(x))\) for \(i\in b\).
For objective evaluation and the two-point zeroth-order method baseline, we compute
\(\Phi_-(x)=\max_{y\in S(x)}f(x,y)\) by sorting the predictor scores
within each bag.

\begin{figure}[!ht]
\centering
\includegraphics[width=.98\linewidth]{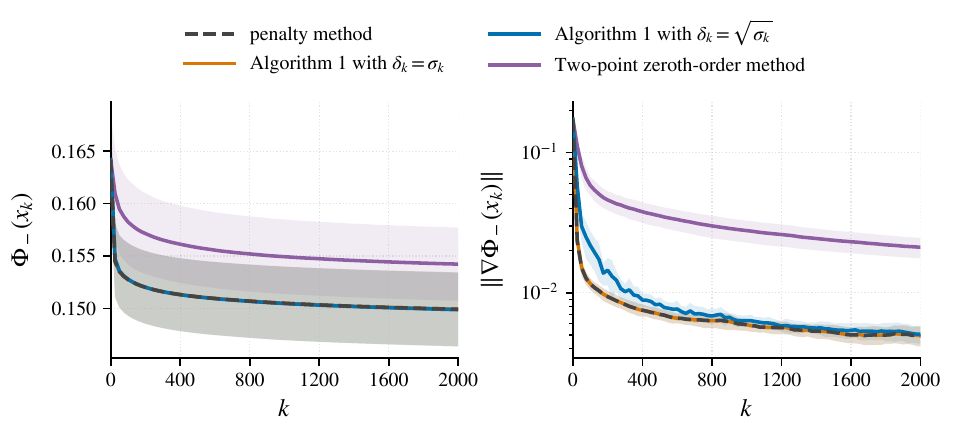}
\caption{Learning from group-level means using California Housing data.
Curves show means over 20 paired seeds, with shaded bands representing
one sample standard deviation above and below the mean.
The two-point zeroth-order method is based on
\cite[Algorithm~1]{LinZhengJordan2022}.}
\label{fig:aggregate}
\end{figure}

We evaluate the hyperobjective and its gradient every 25 iterations.
All recorded iterates lie in regions where \(\Phi_-\) is smooth, and
the gradients are computed from the corresponding explicit formulas.
This instance also admits a specialized direct-gradient method; the comparisons
here are illustrative rather than a claim of superiority over such alternatives.
\Cref{fig:aggregate} shows that all three penalty variants attain lower
mean objective values and smaller mean gradient norms than the two-point
zeroth-order method at \(T=2000\).
The penalty iteration and Algorithm~\ref{alg:randomized-penalty} with
\(\delta_k=\sigma_k\) have nearly identical trajectories.
The variant with \(\delta_k=\sqrt{\sigma_k}\) initially has larger gradient
norms but reaches similar values by \(T=2000\).

\FloatBarrier

\section*{Declarations}
Generative AI tools assisted with literature searches, checking proof arguments, and producing figures. The authors assume responsibility for all content.

\bibliographystyle{amsplain}
\bibliography{references}
\end{document}